\documentclass[a4paper,11pt]{article}

\usepackage{amsthm}
\usepackage{amsmath}
\usepackage{amssymb}
\usepackage[T1]{fontenc}
\usepackage{lmodern}
\usepackage{upquote}
\usepackage{microtype}
\usepackage{tikz}
\usetikzlibrary{arrows.meta,calc,decorations.markings,positioning}
\usepackage[margin=3cm]{geometry}

\newcommand{\df}{\operatorname{df}}

\title{Better coverage by three perfect matchings\\
in cyclically $4$-connected cubic graphs}
\author{J\'an Maz\'ak\\[4pt]
Comenius University\\
Mlynsk\'a dolina\\
842 48 Bratislava\\
Slovakia\\[4pt]
\texttt{jan.mazak@fmph.uniba.sk}}
\date{}

\theoremstyle{definition}
\newtheorem{theorem}{Theorem}
\newtheorem{lemma}[theorem]{Lemma}
\newtheorem{proposition}[theorem]{Proposition}
\newtheorem{corollary}[theorem]{Corollary}

\theoremstyle{remark}

\usepackage[hidelinks]{hyperref}
\begin{document}

\maketitle

\begin{abstract}
For a bridgeless cubic graph $G$, let $m_3(G)$ be the largest fraction of
its edges covered by three perfect matchings. We prove
$m_3(G)\ge 27/35+1/150675$ for $G$ with cyclic connectivity at least $4$.
For any nonnegative weighting of the edges, three perfect matchings
cover at least $149/189$ of the total weight if $G$ has no
cycle-separating $5$-edge cut, and at least $115/143>4/5$ if $G$ has
no cycle-separating edge cuts of sizes $5$, $7$ or $9$.
Every rational in
$[4/5,1)$, $[7/8,1)$, $[25/27,1)$ and $[58/59,1)$ equals $m_3(G)$ for
infinitely many cubic graphs $G$ of cyclic connectivity $3$, $4$, $5$
and $6$, respectively.


\end{abstract}

\section{Introduction}
In 2005, Kaiser, Kr\'al' and Norine~\cite{kaiser2005,kaiser} proved that
three perfect matchings can cover at least $27/35$ of the edges of every
bridgeless cubic graph. The conjectured bound of $4/5$ would be sharp,
as the Petersen graph shows. More than twenty years later, despite further
work on the problem~\cite{esperetmazzuoccolo,macajovamazak}, $27/35$ is
still the best general lower bound known to us. We improve this
bound by an absolute constant for all cyclically $4$-connected cubic
graphs. If a bridgeless cubic graph has no cycle-separating cuts of
sizes $5$, $7$ or $9$, three perfect matchings cover at least
$115/143>4/5$ of the total weight for any nonnegative weighting of
its edges.

All graphs in this paper are finite and simple unless stated
otherwise. For $X\subseteq V(G)$, the edge cut $\delta(X)$ consists of
the edges with exactly one end in $X$. It is \emph{cycle-separating} if
both sides contain a cycle. The cyclic connectivity of a cubic graph is
the minimum size of such a cut, and the graph is cyclically
$c$-connected if this value is at least $c$
(cyclic edge- and vertex-connectivity
coincide~\cite[Proposition~3]{nedela-skoviera-atoms}).
For a bridgeless
cubic graph $G$, let $m_k(G)$ denote the largest fraction of its
edges covered by $k$ perfect matchings, with repetitions allowed.
Its \emph{colouring defect} $\df(G)$~\cite{karabas-defect,steffen} is the least number of edges missed
by three perfect matchings. Thus
$m_3(G)=1-\df(G)/|E(G)|$, and $m_3(G)=1$ precisely when $G$ is
$3$-edge-colourable.

\begin{theorem}\label{thm:cc6lower}
Let $r\ge2$ be an integer and let $G$ be a bridgeless cubic graph
with no cycle-separating cut of size $5,7,\ldots,2r-1$.
For any nonnegative edge weights $w(e)$ of total $W$, there exist
three perfect matchings of $G$ whose union leaves uncovered weight at most
\[
  \frac{2W}{3}\frac{(r+1)(r+2)}{(2r+1)(2r+3)}.
\]
\end{theorem}

For $r=2$ the list $5,7,\ldots,2r-1$ is empty, so
Theorem~\ref{thm:cc6lower} with $r=2$ applies to every bridgeless
cubic graph; with unit weights it gives the bound $27/35$. A
larger $r$ gives a better bound, but a graph of cyclic connectivity
$4$ or $5$ may have a cycle-separating $5$-cut, and then only $r=2$
applies. Our second theorem improves the bound $27/35$ for all graphs
of cyclic connectivity at least $4$.

\begin{theorem}\label{thm:cc4-uniform-gain}
Every cyclically $4$-connected cubic graph $G$ satisfies
$m_3(G)\ge27/35+1/150675$.
\end{theorem}

We prove Theorem~\ref{thm:cc6lower} in Section~\ref{sec:lower} and
Theorem~\ref{thm:cc4-uniform-gain} in Sections~\ref{sec:cc4-gain}
and~\ref{sec:large-perturbation}.

M\'a\v{c}ajov\'a and Maz\'ak~\cite{macajovamazak} proved that for every
rational $r\in[4/5,1)$ there are infinitely many $2$-connected cubic
graphs $G$ with $m_3(G)=r$. For every rational $r\in[9/10,1)$ they
obtained infinitely many cyclically $4$-connected cubic graphs $G$
with $m_3(G)=r$. Agarsk\'y~\cite{agarsky} proved that for every rational
$r\in(23/27,1)$ there are infinitely many cubic graphs $G$ of cyclic
connectivity $3$ with $m_3(G)=r$.

\begin{theorem}\label{thm:main}
Every rational in $[4/5,1)$, $[7/8,1)$, $[25/27,1)$ and $[58/59,1)$
is realized as $m_3(G)$ by infinitely many cubic graphs $G$ of cyclic
connectivity $3$, $4$, $5$ and $6$, respectively.
\end{theorem}

Sections~\ref{sec:cc3}--\ref{sec:cc6} give the constructions. The
graphs have girth $5$ at cyclic connectivities $3$, $4$ and $5$,
and girth $6$ at connectivity $6$.
Table~\ref{tab:summary} summarizes the bounds and interval endpoints.
The ``point upper bound'' column records values attained by
individual examples, giving upper bounds on the minimum possible
$m_3$ at each cyclic connectivity. At connectivity $5$, the flower snark
$J_5$ has $m_3=9/10$, and at connectivity $6$, $J_7$ has $m_3=13/14$.
The point column excludes
the Petersen graph, which has cyclic connectivity $5$ and $m_3=4/5$.

\begin{table}[ht]
\centering\small
\newcommand{\paddedcell}[1]{\raisebox{0pt}[\dimexpr\height+3pt\relax][\dimexpr\depth+3pt\relax]{\shortstack{#1}}}
\renewcommand{\arraystretch}{1.15}
\begin{tabular}{c|c|c|c}
\hline
\paddedcell{cyclic\\connectivity} &
\paddedcell{universal\\lower bound} &
\paddedcell{interval\\left endpoint} & \paddedcell{point\\upper bound} \\ \hline
$3$ & \paddedcell{$27/35$\\$\approx0.7714$} &
\paddedcell{$4/5$\\$=0.8000$} & \paddedcell{$4/5$\\$=0.8000$} \\ \hline
$4$ & \paddedcell{$27/35+1/150675$\\$\approx0.771435$} &
\paddedcell{$7/8$\\$=0.8750$} & \paddedcell{$7/8$\\$=0.8750$} \\ \hline
$5$ & \paddedcell{$27/35+1/150675$\\$\approx0.771435$} &
\paddedcell{$25/27$\\$\approx0.9259$} & \paddedcell{$9/10$\\$=0.9000$} \\ \hline
$6$ & \paddedcell{$149/189$\\$\approx0.7884$} &
\paddedcell{$58/59$\\$\approx0.9831$} & \paddedcell{$13/14$\\$\approx0.9286$} \\ \hline
\end{tabular}
\caption{Intervals and bounds for $m_3$ by cyclic connectivity.}
\label{tab:summary}
\end{table}

The theorems and lemmas are proved in Lean, with Edmonds's
perfect matching polytope theorem used as an axiom where needed.
The supplement~\cite{defect-ratio-supplement}
contains the Lean sources, proof certificates and Python scripts for
replaying finite checks, including checks of the graph examples used
in the paper.

\section{Lower bounds based on odd cuts}
\label{sec:lower}

Write $\delta(v)=\delta(\{v\})$. We call $\delta(X)$ an
\emph{odd cut} if $|X|$ is odd. In a cubic graph, a cut has the same
parity as the number of vertices on either side. Summing the degrees
on one side counts each internal edge twice and each cut edge once.
Every perfect matching uses an odd number of edges of an odd cut,
since the vertices matched within the odd set come in pairs.

For an edge set $A$ of $G$, its \emph{incidence vector}
$\chi_A:E(G)\to\{0,1\}$ equals $1$ on $A$ and $0$ elsewhere. In
particular, $\chi_{E(G)}$ equals $1$ on every edge.
The convex hull of the incidence vectors of all perfect matchings of
$G$ in $\mathbb R^{E(G)}$ is the
\emph{perfect matching polytope} of $G$.
For an edge weighting $x:E(G)\to\mathbb R$ and an edge set $A$ of $G$,
write $x(A)=\sum_{e\in A}x(e)$. The \emph{vertex sum} of $x$ at a
vertex $v$ of $G$ is $x(\delta(v))$. By the perfect matching case of
Edmonds's theorem~\cite[Theorem (P)]{edmonds}, $x$ belongs to the
perfect matching polytope exactly when it satisfies the following
conditions.
\begin{enumerate}
 \renewcommand{\theenumi}{(\roman{enumi})}
 \renewcommand{\labelenumi}{\theenumi}
 \item\label{cond:pm-nonnegative} $x(e)\ge0$ for every edge $e$.
 \item\label{cond:pm-vertex} $x(\delta(v))=1$ for every vertex $v$.
 \item\label{cond:pm-odd-cut} $x(K)\ge1$ for every odd cut $K$.
\end{enumerate}
We call such an $x$ a \emph{fractional perfect matching}.

Let $x$ satisfy \ref{cond:pm-nonnegative} and
\ref{cond:pm-vertex}. An odd cut that is not cycle-separating can be
written as $\delta(S)$ with $G[S]$ a forest. In a cubic graph,
$|S|\equiv|\delta(S)|\pmod 2$, so $|S|$ is odd. The next lemma gives
$x(\delta(S))\ge1$. Thus \ref{cond:pm-odd-cut} needs to be checked
only for cycle-separating odd cuts.

\begin{lemma}[Odd cuts with a forest side]\label{lem:forest-side}
Let $x$ be a nonnegative edge weighting of a graph $G$ whose vertex
sums all equal $1$. If $S\subseteq V(G)$ has odd size and induces a
forest, then $x(\delta(S))\ge1$.
\end{lemma}

\begin{proof}
The forest $G[S]$ is bipartite. Its two colour classes $S_1$ and
$S_2$ have different sizes because $|S|$ is odd; say $|S_1|>|S_2|$.
For $i\in\{1,2\}$, let $K_i$ be the set of edges of $\delta(S)$ with an end
in $S_i$. Then
\begin{align*}
 x(\delta(S))&=x(K_1)+x(K_2)\ge x(K_1)-x(K_2)
 =\sum_{v\in S_1}x(\delta(v))-\sum_{v\in S_2}x(\delta(v))\\
 &=\sum_{v\in S_1}1-\sum_{v\in S_2}1
 =|S_1|-|S_2|\ge1 .
\end{align*}
\end{proof}

In particular, if $G$ is a cubic graph of cyclic connectivity
at least $c\ge3$, then every edge weighting $x$ with vertex sums $1$
and edge weights at least $1/c$ is a fractional perfect matching.
Indeed, by Lemma~\ref{lem:forest-side} we need only check cycle-separating
odd cuts $K$, and for these $x(K)\ge |K|/c\ge1$.

Fractional perfect matchings can be read as probabilities. A
\emph{random perfect matching} $N$ of $G$ is a perfect matching chosen
according to a probability distribution on the perfect matchings of
$G$. Its \emph{values} are the perfect matchings of positive
probability, and its \emph{marginals} form the edge weighting whose
value at $e$ is the probability $\Pr(e\in N)$.

\begin{lemma}[Random perfect matchings]\label{lem:matching-averaging}
Let $x$ be a fractional perfect matching of a graph $G$.
\begin{enumerate}
 \renewcommand{\theenumi}{(\alph{enumi})}
 \renewcommand{\labelenumi}{\theenumi}
 \item\label{avg:random} There is a random perfect matching $N$ of
 $G$ with marginals $x$.
 \item\label{avg:exists} For every edge weighting $w$ of $G$, some
 perfect matching $M$ of $G$ satisfies
 $w(M)\ge\sum_{e\in E(G)}w(e)x(e)$. If $N$ is a random perfect matching
 with marginals $x$, then $M$ can be taken among the values of $N$.
 \item\label{avg:tight} If $K$ is an odd cut of $G$ with $x(K)=1$ and
 $N$ is a random perfect matching with marginals $x$, then every value
 of $N$ contains exactly one edge of $K$.
\end{enumerate}
\end{lemma}

\begin{proof}
The vertices of the perfect matching polytope are the incidence
vectors of perfect matchings, so
$x=\sum_{i=1}^t\lambda_i\chi_{M_i}$ for some perfect matchings
$M_1,\ldots,M_t$ of $G$ and positive coefficients
$\lambda_1,\ldots,\lambda_t$ with sum $1$. Choosing $M_i$ with
probability $\lambda_i$ gives a random perfect matching $N$ with
$\Pr(e\in N)=\sum_{i:e\in M_i}\lambda_i=x(e)$ for every edge $e$. This
proves \ref{avg:random}.

Let $N$ be any random perfect matching with marginals $x$ and let $w$
be an edge weighting. The number $w(N)$ is the sum of $w(e)$ over the
edges $e$ of $N$, so by linearity of expectation its expected value is
\begin{equation}\label{eq:matching-average}
 \sum_{e\in E(G)}w(e)\Pr(e\in N)=\sum_{e\in E(G)}w(e)x(e).
\end{equation}
Some value $M$ of $N$ has $w(M)$ at least as large as the expected
value, which proves \ref{avg:exists}.

For \ref{avg:tight}, take $w(e)=1$ on $K$ and $w(e)=0$ elsewhere, so
that $w(N)=|N\cap K|$. By \eqref{eq:matching-average}, the expected
value of $|N\cap K|$ is $x(K)=1$. Every perfect matching contains at
least one edge of the odd cut $K$, so $|M\cap K|\ge1$ for every
value $M$ of $N$. Since the
values have positive probabilities, the expected value $1$ forces
$|M\cap K|=1$ for every value $M$.
\end{proof}

When $x$ is a fractional perfect matching, we speak of a \emph{random
perfect matching with marginals $x$}; it exists by
Lemma~\ref{lem:matching-averaging}\ref{avg:random}.

We start from the bound of Kaiser, Kr\'al' and Norine, which is the
case $r=2$ of Theorem~\ref{thm:cc6lower} with unit weights. Both of
our lower bounds are obtained from its proof:
Theorem~\ref{thm:cc6lower} by replacing the constants, and
Theorem~\ref{thm:cc4-uniform-gain} by perturbing the marginals. We
therefore first sketch that proof, in the language of random perfect
matchings, to show how the three matchings are chosen and where the
constant $27/35$ comes from. The checks omitted in the sketch are
carried out in the proof of Theorem~\ref{thm:cc6lower}.

\begin{proposition}[Kaiser, Kr\'al' and Norine~{\cite[Theorem~1]{kaiser}}]\label{prop:three-random}
Every bridgeless cubic graph $G$ satisfies $m_3(G)\ge27/35$.
\end{proposition}

\begin{proof}[Sketch of proof]
We choose random perfect matchings $N_1$, $N_2$ and $N_3$ of $G$ in
this order. Each is given by its marginals, which depend on the values
of the previous matchings.

The first matching $N_1$ has marginals $z_1=\chi_{E(G)}/3$.
It is well known that $z_1$ is a fractional perfect matching:
its vertex sums are $1$, and an odd cut of a bridgeless cubic graph
has odd size at least $3$, so its weight is at least $1$. Thus $N_1$
exists by Lemma~\ref{lem:matching-averaging}\ref{avg:random}, and it
misses each edge with probability $2/3$. Moreover, every $3$-cut has
weight exactly $1$ under $z_1$, so every value of $N_1$ contains
exactly one edge of each $3$-cut by
Lemma~\ref{lem:matching-averaging}\ref{avg:tight}.

Given $N_1$, the second matching
$N_2$ has marginals $z_2=(2\chi_{E(G)}-\chi_{N_1})/5$, which is $1/5$ on
$N_1$ and $2/5$ on the other edges. Since the marginal of an
edge is the probability that $N_2$ contains it, $N_2$ misses each edge
outside $N_1$ with probability $1-2/5=3/5$. Given $N_1$ and $N_2$, the third matching
$N_3$ has marginals $z_3=(5z_2+\chi_{E(G)}-\chi_{N_2})/7$, that is,
\[
 z_3(e)=\begin{cases}
  1/7 & \text{if } e\in N_1\cap N_2,\\
  2/7 & \text{if } e \text{ lies in exactly one of } N_1 \text{ and } N_2,\\
  3/7 & \text{if } e \text{ lies in neither.}
 \end{cases}
\]
Thus $N_3$ misses each edge that lies in neither $N_1$ nor
$N_2$ with probability $1-3/7=4/7$. Hence every edge of $G$ lies in none of the three
matchings with probability
$\frac23\cdot\frac35\cdot\frac47=\frac8{35}$. The expected number of
uncovered edges is $8|E(G)|/35$, so some values of $N_1$, $N_2$ and
$N_3$ cover at least $27/35$ of the edges.

It remains to check that $z_2$ and $z_3$ are fractional
perfect matchings. Conditions \ref{cond:pm-nonnegative} and
\ref{cond:pm-vertex} are immediate: the weights are positive and the
vertex sums are $(1+2+2)/5$ and $(5+3-1)/7$.
Condition~\ref{cond:pm-odd-cut} is the interesting one, and we fully verify
it in the proof of Theorem~\ref{thm:cc6lower}. The main
tool is again Lemma~\ref{lem:matching-averaging}\ref{avg:tight}. Since
$N_1$ contains exactly one edge of each $3$-cut, $z_2$ gives every $3$-cut
weight $(1+2+2)/5=1$. Similarly, $N_2$
contains exactly one edge of each odd cut of weight $1$ under $z_2$,
so $z_3$ gives such a cut weight at least $1$. For $r\ge3$ the proof
also uses Lemma~\ref{lem:forest-side}, for odd cuts that are not
cycle-separating.
\end{proof}

\begin{proof}[Proof of Theorem~\ref{thm:cc6lower}]
Let $p=2r+1$. As in the sketch above, we choose random perfect
matchings $N_1$, $N_2$ and $N_3$ of $G$ in this order. Given the
values of the previous matchings, $N_i$ has marginals $z_i$, where
\[
 z_1=\frac{\chi_{E(G)}}3,\qquad
 z_2=\frac{r\chi_{E(G)}-(r-1)\chi_{N_1}}{p},\qquad
 z_3=\frac{pz_2+\chi_{E(G)}-\chi_{N_2}}{p+2}.
\]
For $r=2$ these are the weightings of the sketch. In each of the three
steps below we check that $z_i$ is a fractional perfect matching, so
that $N_i$ exists by
Lemma~\ref{lem:matching-averaging}\ref{avg:random}, and we find the
probability that $N_i$ misses an edge missed by the previous
matchings.

\emph{First matching.} As shown in the sketch, $z_1$ is a fractional
perfect matching, $N_1$ misses each edge with probability $2/3$, and
every value of $N_1$ contains exactly one edge of each $3$-cut.

\emph{Second matching.} Fix a value of $N_1$. The weighting $z_2$ is
$1/p$ on $N_1$ and $r/p$ on the other edges. Its vertex sums are
$(1+2r)/p=1$. Let $K$ be an odd cut. If $|K|=3$, then $K$ has one
edge in $N_1$, so $z_2(K)=(1+2r)/p=1$. If $|K|\ge p$, then
$z_2(K)\ge|K|/p\ge1$. Otherwise $|K|$ is one of $5,7,\ldots,2r-1$, so
$K$ is not cycle-separating by the hypothesis of the theorem (this is the only step that uses the hypothesis).
One of
its sides then induces a forest, and $z_2(K)\ge1$ by
Lemma~\ref{lem:forest-side}. Thus $z_2$ is a fractional perfect matching. Given $N_1$,
let $N_2$ be a random perfect matching with marginals $z_2$. An
edge $e$ outside $N_1$ has $z_2(e)=r/p$, so $N_2$ contains $e$ with
probability $r/p$ and misses it with probability $1-r/p=(r+1)/p$.

\emph{Third matching.} Fix values of $N_1$ and $N_2$. The numerator
of $z_3$ is positive at each edge, since $pz_2(e)\ge1$. At each vertex, the weights on the
incident edges sum to $p$ in $pz_2$, to $3$ in $\chi_{E(G)}$ and to $1$
in $\chi_{N_2}$, so the vertex sums of $z_3$ are $(p+3-1)/(p+2)=1$. Let
$K$ be an odd cut. Summing the formula for $z_3(e)$ over the edges
$e\in K$ gives
\begin{equation}\label{eq:third-cut-weight}
 (p+2)z_3(K)=pz_2(K)+|K\setminus N_2|.
\end{equation}
Each edge of $K$ contributes $1$ to $pz_2(K)$, with an extra $r-1$ if
it lies outside $N_1$, so
$$
pz_2(K)=|K|+(r-1)|K\setminus N_1|.
$$
Since $K$
is an odd cut, $|K|$ is odd and $N_1$ uses an odd number of edges of
$K$. Therefore $|K\setminus N_1|$ is even and $pz_2(K)$ is an odd
integer. Since $z_2(K)\ge1$ and $p$ is odd, either $pz_2(K)\ge p+2$ or
$pz_2(K)=p$. In the first case \eqref{eq:third-cut-weight} gives
$(p+2)z_3(K)\ge p+2$. In the second case $z_2(K)=1$, so every value of
$N_2$ contains exactly one edge of $K$ by
Lemma~\ref{lem:matching-averaging}\ref{avg:tight}. Then
$|K\setminus N_2|=|K|-1\ge2$, and again $(p+2)z_3(K)\ge p+2$. Thus $z_3$
is a fractional perfect matching. Given $N_1$ and $N_2$, let $N_3$ be
a random perfect matching with marginals $z_3$. Let $e$ be
an edge in neither $N_1$ nor $N_2$. Then $z_2(e)=r/p$, so
\[
 z_3(e)=\frac{pz_2(e)+\chi_{E(G)}(e)-\chi_{N_2}(e)}{p+2}
 =\frac{r+1-0}{p+2}=\frac{r+1}{p+2}.
\]
Hence $N_3$ misses $e$ with probability
$1-z_3(e)=(r+2)/(p+2)$.

\emph{Conclusion.} Let $e$ be an edge of $G$. The matching $N_1$
misses $e$ with probability $2/3$. For every value of $N_1$ that
misses $e$, the matching $N_2$ misses $e$ with probability $(r+1)/p$,
and for all such values of $N_1$ and $N_2$, the matching $N_3$ misses
$e$ with probability $(r+2)/(p+2)$. Hence $e$ lies in none of the
three matchings with probability
\[
 \frac23\cdot\frac{r+1}{p}\cdot\frac{r+2}{p+2}
 =\frac23\,\frac{(r+1)(r+2)}{(2r+1)(2r+3)}.
\]
By linearity of expectation, the expected weight of the edges in none
of the three matchings is $W$ times this probability, so for some
values of $N_1$, $N_2$ and $N_3$ the uncovered weight is at most that.
\end{proof}

With unit weights and $r=3$, the theorem gives $m_3\ge149/189$ in the
absence of cycle-separating $5$-cuts. For graphs of cyclic
connectivity at least $2r$, the bound of the theorem tends to $5/6$
as $r$ grows.

\section{Improved bound for cyclic connectivity 4}
\label{sec:cc4-gain}

Now we prove Theorem~\ref{thm:cc4-uniform-gain}. Let $G$ be a
cyclically $4$-connected cubic graph of order $n$. For now let $N_1$
be any fixed perfect matching of $G$. We will choose $N_2$ and $N_3$
at random, in this order.

\paragraph{The choice of marginals.}
Let $u_i(e)$ be $1$ if $N_i$ misses $e$ and $0$ otherwise.
The marginals in the proof of Proposition~\ref{prop:three-random}
can then be written as
\[
 z_2=\frac{1+u_1}{5},\qquad z_3=\frac{1+u_1+u_2}{7},
\]
where $1$ denotes the constant weighting. Thus each edge of a cut $K$
contributes $1/7$ to $z_3(K)$, plus $1/7$ if $N_1$ misses it and
another $1/7$ if $N_2$ misses it. We want to perturb the two
marginals in opposite directions, using the same edge weighting $h$.
We must therefore choose $h$ before we know $N_2$. The difficulty is
that the odd cuts of weight $1$ under $z_3$ may depend on $N_2$.

Consider a $5$-cut $K$ with exactly two edges outside $N_1$.
If $N_2$ contains all of $K$, only these two edges contribute an
extra $1/7$ each, so $z_3(K)=(5+2)/7=1$.
We can increase the contribution of the two edges missed by $N_1$
by transferring half the coefficient of $u_2$ to $u_1$. This gives
\[
 z_3'=\frac{1+\frac32u_1+\frac12u_2}{7}.
\]
Now $z_3'(K)\ge(5+3)/7=8/7$. Each $u_i$ has vertex sums $2$, so
$z_3'$ still has vertex sums $1$. Moreover, on edges missed by both
matchings, the only ones where $N_3$ can increase the coverage,
$z_3'$ still equals $3/7$.

\paragraph{The gain from the perturbation.}
Our perturbation is a real edge weighting $h:E(G)\to\mathbb R$.
We choose it after fixing $N_1$ and before choosing $N_2$. Recall that
$h(A)=\sum_{e\in A}h(e)$ for any set $A$ of edges. We call $h$
\emph{admissible for $N_1$} if it satisfies the following conditions.
\begin{enumerate}
\item $h(\delta(v))=0$ at every vertex $v$.
\item $h(N_1)\le0$.
\item $|h(e)|\le1$ for every edge $e$.
\item\label{cond:cc4-matching-cuts} $h(K)\le0$ for every cut $K\subseteq N_1$, with equality
whenever $|K|=5$.
\end{enumerate}
The first two conditions will give us a bound on the expected number
of uncovered edges. The last two will help us keep the marginals
inside the perfect matching polytope.

Fix an admissible $h$. For $\alpha,\beta>0$ put
\[
 x_2=z_2+\alpha h,\qquad x_3=z_3'-\beta h.
\]
Suppose for the moment that we can choose $N_2$ with marginals $x_2$
and, given any value of $N_2$, choose $N_3$ with marginals $x_3$.
Fix an edge $e\notin N_1$. Since $u_1(e)=1$, we have $z_2(e)=2/5$.
The marginal $x_2(e)$ is the probability that $N_2$ contains $e$, so
\[
 \Pr(e\notin N_2)=1-x_2(e)=\frac35-\alpha h(e).
\]
Now fix any value of $N_2$ that misses $e$. Then $u_1(e)=u_2(e)=1$,
so $z_3'(e)=3/7$. Given this value of $N_2$, the probability that
$N_3$ also misses $e$ is
\[
 1-x_3(e)=1-\left(\frac37-\beta h(e)\right)=\frac47+\beta h(e).
\]
This probability is the same for every value of $N_2$ that misses $e$.
Multiplying the two probabilities, we find that $e$ remains uncovered
with probability
\begin{equation}\label{eq:cc4-edge-uncovered}
 \left(\frac35-\alpha h(e)\right)\left(\frac47+\beta h(e)\right)
 =\frac{12}{35}-\left(\frac{4\alpha}{7}-\frac{3\beta}{5}\right)h(e)
 -\alpha\beta h(e)^2.
\end{equation}

The quadratic term gives a gain for either sign of $h(e)$.
To deal with the linear term, we need the sum of $h$ over the edges
outside $N_1$. By the first condition, the three weights at each
vertex add up to zero. Summing over all vertices counts each edge
once at each end, so
\[
 0=\sum_{v\in V(G)}h(\delta(v))=2\sum_{e\in E(G)}h(e).
\]
Splitting the sum over all edges into two parts gives
\[
 0=h(N_1)+\sum_{e\notin N_1}h(e),\qquad
 \sum_{e\notin N_1}h(e)=-h(N_1).
\]
For our fixed $N_1$, write $S(h)=\sum_{e\notin N_1}h(e)^2$. Removing $N_1$ leaves two
edges at each vertex, hence $n$ edges in all.

Let $U$ be the number of uncovered edges. Summing
\eqref{eq:cc4-edge-uncovered} over the $n$ edges outside $N_1$ and
using linearity of expectation gives
\begin{equation}\label{eq:cc4-uncovered}
\begin{aligned}
 \mathbb E U=\sum_{e\notin N_1}\Pr(e\notin N_2\cup N_3)
 &=\frac{12n}{35}-\left(\frac{4\alpha}{7}-\frac{3\beta}{5}\right)
   \sum_{e\notin N_1}h(e)-\alpha\beta\sum_{e\notin N_1}h(e)^2\\
 &=\frac{12n}{35}+\left(\frac{4\alpha}{7}-\frac{3\beta}{5}\right)h(N_1)
   -\alpha\beta S(h).
\end{aligned}
\end{equation}
We take $\alpha=2/35$ and $\beta=1/35$. The coefficient of $h(N_1)$
is then $19/1225>0$. By the second condition, $h(N_1)\le0$, so the
middle term can only decrease the expected number of uncovered edges.
The first term alone would give the covered fraction
$1-(12n/35)/(3n/2)=27/35$. To improve this fraction by a fixed
amount, it suffices to find an admissible $h$ for which $S(h)$
is at least a fixed positive multiple of $n$.

\begin{samepage}
\paragraph{Preserving the odd-cut inequalities.}
We first dispose of cuts of size less than $4$. We will
also use the following observation in Section~\ref{sec:cc4}.

\begin{lemma}\label{lem:cc4-singleton}
In a cyclically $4$-connected cubic graph, every cut of size
less than $4$ with both sides nonempty has a singleton side.
\end{lemma}

\begin{proof}
By cyclic connectivity one side induces a forest. If it has
$t$ vertices and $c$ components, it has $t-c$ edges. Each of these
edges is counted twice in the degree sum $3t$, so the cut has size
$3t-2(t-c)=t+2c$. Since $c\ge1$ and $t+2c<4$, we have $t=1$.
\end{proof}
\end{samepage}

Why do we single out cuts $K\subseteq N_1$ in
condition~\ref{cond:cc4-matching-cuts}? On these cuts $u_1(K)=0$, so increasing the
coefficient of $u_1$ did not help. We require $h(K)\le0$ so that
$x_3(K)=z_3'(K)-\beta h(K)\ge z_3'(K)$. But if $|K|=5$, then
$z_2(K)=1$, and we also need $x_2(K)=1+\alpha h(K)\ge1$.
Since $\alpha>0$, this requires $h(K)\ge0$. The two requirements
together force $h(K)=0$, which explains why
condition~\ref{cond:cc4-matching-cuts} requires equality on these $5$-cuts.

To choose $N_2$ and $N_3$ with the prescribed marginals,
we apply Lemma~\ref{lem:matching-averaging}\ref{avg:random} twice.
It suffices to show that $x_2$ belongs to the perfect matching polytope
and that $x_3$ belongs to it for every value of $N_2$ with positive
probability. We check Edmonds's conditions \ref{cond:pm-nonnegative}
and \ref{cond:pm-vertex} for both weightings together.

\emph{Nonnegativity.} For every edge $e$ we have $|h(e)|\le1$, so
\[
\begin{aligned}
 x_2(e)&=\frac{1+u_1(e)}5+\alpha h(e)
 \ge\frac15-\alpha=\frac15-\frac{2}{35}=\frac17,\\[6pt]
 x_3(e)&=\frac{1+\frac32u_1(e)+\frac12u_2(e)}7-\beta h(e)
 \ge\frac17-\beta=\frac17-\frac{1}{35}=\frac{4}{35}.
\end{aligned}
\]

\emph{Vertex sums.} Since $h$ has vertex sums $0$, adding
$\alpha h$ to $z_2$ or subtracting $\beta h$ from $z_3'$ leaves all
vertex sums equal to $1$.

\emph{$3$-cuts.} By Lemma~\ref{lem:cc4-singleton}, $G$ has no
bridges and every $3$-cut consists of the three edges at a vertex.
Thus every $3$-cut has weight $1$ under both $x_2$ and $x_3$.

\emph{Odd cuts for $x_2$.} Since $x_2(e)\ge1/7$, every cut
of size at least $7$ has weight at least $1$.
Let $K$ be a $5$-cut. If $K\subseteq N_1$, then $h(K)=0$ by
condition~\ref{cond:cc4-matching-cuts}, so $x_2(K)=z_2(K)=1$.
Otherwise at least two edges of $K$ lie outside $N_1$, since $N_1$
contains an odd number of edges of $K$. Since $|h(e)|\le1$ on each of
the five edges, $h(K)\ge-5$. Hence
\[
 x_2(K)=\frac{5+u_1(K)}5+\alpha h(K)
 \ge\frac75-5\alpha=\frac{39}{35}>1.
\]
Choose a random perfect matching $N_2$ with marginals $x_2$.

\emph{Odd cuts for $x_3$.} Fix a value of $N_2$ and let $K$
be an odd cut of size $k\ge5$. If $K\nsubseteq N_1$, the same parity
argument gives $u_1(K)\ge2$. Since $u_2(K)\ge0$ and $h(K)\le k$, we obtain
\[
 x_3(K)=\frac{k+\frac32u_1(K)+\frac12u_2(K)}7-\beta h(K)
 \ge\frac{k+3}{7}-\frac{k}{35}\ge1.
\]
If $K\subseteq N_1$, then $h(K)\le0$, so
$x_3(K)\ge z_3'(K)\ge k/7$. This suffices for $k\ge7$.

For a $5$-cut $K\subseteq N_1$ we use the equality $x_2(K)=1$.
By Lemma~\ref{lem:matching-averaging}\ref{avg:tight}, every value of
$N_2$ contains exactly one edge of $K$. Thus $u_2(K)=4$,
and since $h(K)=0$ we have $x_3(K)=z_3'(K)=(5+4/2)/7=1$.
Hence $x_3$ is a fractional perfect matching and we can choose $N_3$
with these marginals.

The following lemma, proved in Section~\ref{sec:large-perturbation},
provides the required perturbation.

\begin{lemma}\label{lem:large-perturbation}
Let $N_1$ be a perfect matching of $G$ chosen so that the $2$-factor
$G-N_1$ has as few pentagons as possible. Then there is an admissible
weighting $h$ for $N_1$ satisfying $S(h)\ge n/164$.
\end{lemma}

\begin{proof}[Proof of Theorem~\ref{thm:cc4-uniform-gain}]
Choose $N_1$ and $h$ as in Lemma~\ref{lem:large-perturbation}.
Since $h(N_1)\le0$, the expected number of
uncovered edges in \eqref{eq:cc4-uncovered} is at most
$12n/35-\alpha\beta n/164$. Some choice of $N_2$ and $N_3$ leaves
at most this many edges uncovered. Since $|E(G)|=3n/2$, we obtain
\begin{align*}
 m_3(G)&\ge 1-\frac{12n/35-\alpha\beta n/164}{3n/2}
 =1-\frac{8}{35}+\frac{2\alpha\beta}{3\cdot164}\\
 &=\frac{27}{35}+\frac{4}{3\cdot35^2\cdot164}
 =\frac{27}{35}+\frac{1}{150675}.
\end{align*}
\end{proof}

A more careful analysis suggests that the same method, with a finer count of the
pentagons of $G-N_1$ and a different choice of the perturbation parameters, gives the stronger
gain $2/51555$ in place of $1/150675$. We do not include this refinement, since the better
constant does not justify the additional length and the technical case analysis.

Each lower bound in Table~\ref{tab:summary} applies at cyclic
connectivity at least $c$. Theorem~\ref{thm:cc6lower} with unit weights
and $r=3$ gives the entry for $c=6$, since cyclic connectivity at
least $6$ excludes cycle-separating $5$-cuts.
Theorem~\ref{thm:cc4-uniform-gain}
gives the entries for $c\in\{4,5\}$.

\section{Finding a large perturbation}
\label{sec:large-perturbation}

We prove Lemma~\ref{lem:large-perturbation} using the notation
of Section~\ref{sec:cc4-gain}.
The main restriction is that $h$ must sum to zero on every $5$-cut
contained in $N_1$. These cuts can be numerous and can cross. We
study how they divide the cycles of $G-N_1$. Pentagons will be the
hardest cycles to account for, which is why we will later choose $N_1$ to
minimize their number.

\paragraph{Regions of the $5$-cuts.}
A cut $\delta(X)$ of $G$ is contained in $N_1$ precisely when no
edge of $G-N_1$ crosses it, that is, when $X$ is the union of the vertex
sets of some cycles of $G-N_1$. Edges of $N_1$ may join these cycles
inside $X$. Such a cut \emph{separates} two cycles of $G-N_1$ if they lie
on different sides. Call two cycles of $G-N_1$ \emph{equivalent} if no
$5$-cut contained in $N_1$ separates them. This is an equivalence
relation. To see transitivity, suppose that $C$ and $C''$ are each
equivalent to $C'$. For every such cut, both lie on the side containing
$C'$, so they are equivalent to each other.
The equivalence classes are the \emph{regions}, and we identify a region with
the set of vertices of its cycles. The regions depend only on $G$ and
$N_1$.

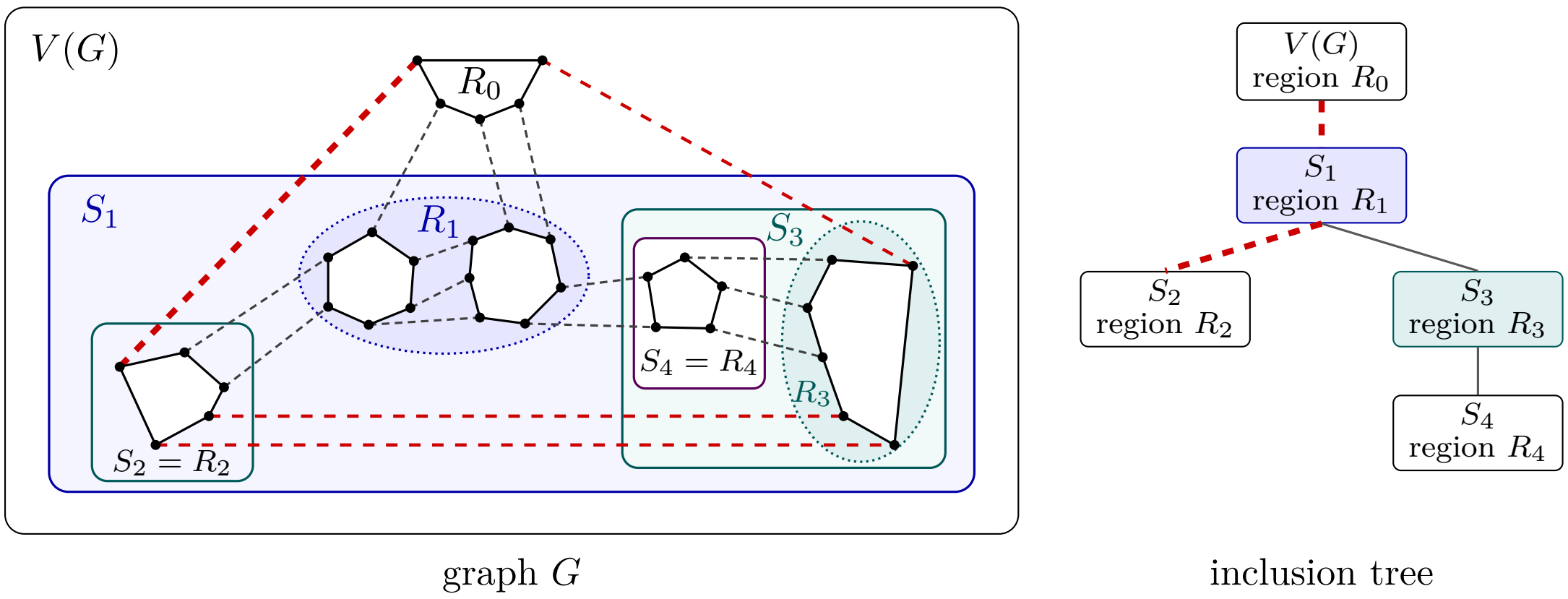
\begin{figure}[htbp]
\centering
\begin{tikzpicture}[
  x=1.06cm,y=1.10cm,
  side/.style={draw=blue!65!black,semithick,rounded corners=5pt},
  child/.style={draw=teal!70!black,semithick,rounded corners=4pt},
  grandchild/.style={draw=violet!70!black,semithick,rounded corners=3pt},
  region/.style={densely dotted,semithick},
  circuit/.style={draw,semithick,fill=white},
  matching/.style={draw=black!75,semithick,dash pattern=on 2pt off 1.4pt},
  betweenbranches/.style={draw=red!80!black,dashed,line width=.85pt},
  exampleedge/.style={betweenbranches,line width=1.6pt},
  treeedge/.style={draw=black!65,semithick},
  treenode/.style={draw,rounded corners=2pt,fill=white,
                   minimum width=1.55cm,minimum height=.62cm,
                   align=center,inner sep=2pt,font=\scriptsize}
]
  \draw[rounded corners=5pt] (0,0) rectangle (8.75,4.38);
  \node[anchor=north west,font=\small] at (.09,4.30) {$V(G)$};
  \draw[side,fill=blue!4] (.38,.35) rectangle (8.37,2.98);
  \node[anchor=north west,font=\small,text=blue!65!black] at (.52,2.94)
    {$S_1$};
  \draw[child] (.75,.44) rectangle (2.14,1.75);
  \draw[child,fill=teal!5] (5.33,.55) rectangle (8.12,2.70);
  \draw[grandchild,fill=white] (5.43,1.21) rectangle (6.56,2.46);
  \node[font=\small,text=teal!70!black] at (6.74,2.53) {$S_3$};
  \draw[region,draw=blue!65!black,fill=blue!10]
    (3.79,2.15) ellipse [x radius=1.25,y radius=.65];
  \draw[region,draw=teal!70!black,fill=teal!12]
    (7.39,1.60) ellipse [x radius=.68,y radius=1];

  \coordinate (b1) at (.99,1.39);
  \coordinate (b2) at (1.55,1.51);
  \coordinate (b3) at (1.89,1.22);
  \coordinate (b4) at (1.76,.98);
  \coordinate (b5) at (1.30,.74);
  \coordinate (p1) at (2.79,2.30);
  \coordinate (p2) at (2.79,1.89);
  \coordinate (p3) at (3.14,1.74);
  \coordinate (p4) at (3.50,1.88);
  \coordinate (p5) at (3.53,2.27);
  \coordinate (p6) at (3.17,2.51);
  \coordinate (q1) at (4.01,2.13);
  \coordinate (q2) at (4.10,1.80);
  \coordinate (q3) at (4.49,1.75);
  \coordinate (q4) at (4.80,2.05);
  \coordinate (q5) at (4.71,2.45);
  \coordinate (q6) at (4.35,2.55);
  \coordinate (q7) at (4.04,2.44);
  \coordinate (e1) at (3.56,3.94);
  \coordinate (e2) at (3.76,3.58);
  \coordinate (e3) at (4.10,3.45);
  \coordinate (e4) at (4.44,3.58);
  \coordinate (e5) at (4.64,3.94);
  \coordinate (d1) at (5.55,2.14);
  \coordinate (d2) at (5.87,2.30);
  \coordinate (d3) at (6.19,2.06);
  \coordinate (d4) at (6.09,1.71);
  \coordinate (d5) at (5.62,1.72);
  \coordinate (s1) at (7.14,2.28);
  \coordinate (s2) at (6.93,1.88);
  \coordinate (s3) at (7.06,1.47);
  \coordinate (s4) at (7.24,.98);
  \coordinate (s5) at (7.68,.74);
  \coordinate (s6) at (7.84,2.23);

  \draw[exampleedge] (b1)--(e1);
  \foreach \s/\t in {b4/s4,b5/s5,s6/e5}
    \draw[betweenbranches] (\s)--(\t);
  \foreach \s/\t in {b2/p1,b3/p2,
                     p3/q2,p4/q1,p5/q7,p6/e2,
                     q6/e3,q5/e4,q3/d5,q4/d1,
                     d2/s1,d3/s2,d4/s3}
    \draw[matching] (\s)--(\t);

  \draw[circuit] (b1)--(b2)--(b3)--(b4)--(b5)--cycle;
  \draw[circuit] (d1)--(d2)--(d3)--(d4)--(d5)--cycle;
  \draw[circuit] (e1)--(e2)--(e3)--(e4)--(e5)--cycle;
  \draw[circuit] (p1)--(p2)--(p3)--(p4)--(p5)--(p6)--cycle;
  \draw[circuit] (q1)--(q2)--(q3)--(q4)--(q5)--(q6)--(q7)--cycle;
  \draw[circuit] (s1)--(s2)--(s3)--(s4)--(s5)--(s6)--cycle;
  \foreach \v in {b1,b2,b3,b4,b5,d1,d2,d3,d4,d5,e1,e2,e3,e4,e5,
                  p1,p2,p3,p4,p5,p6,q1,q2,q3,q4,q5,q6,q7,
                  s1,s2,s3,s4,s5,s6}
    \fill (\v) circle (1.3pt);
  \node[font=\scriptsize] at (1.445,.59) {$S_2=R_2$};
  \node[font=\scriptsize] at (5.995,1.43) {$S_4=R_4$};
  \node[font=\small] at (4.10,3.75) {$R_0$};
  \node[font=\small,text=blue!65!black] at (3.75,2.60) {$R_1$};
  \node[font=\scriptsize,text=teal!70!black] at (6.97,1.17) {$R_3$};
  \node[font=\small,anchor=north] at (4.375,-.08) {graph $G$};

  \begin{scope}[xshift=10.62cm]
    \node[treenode] (root) at (1.35,3.93)
      {$V(G)$\\[-1pt]region $R_0$};
    \node[treenode,draw=blue!65!black,fill=blue!10]
      (a) at (1.35,2.90) {$S_1$\\[-1pt]region $R_1$};
    \node[treenode] (b) at (0,1.87) {$S_2$\\[-1pt]region $R_2$};
    \node[treenode,draw=teal!70!black,fill=teal!12]
      (c) at (2.7,1.87) {$S_3$\\[-1pt]region $R_3$};
    \node[treenode] (d) at (2.7,.84) {$S_4$\\[-1pt]region $R_4$};
    \draw[exampleedge] (root.south)--(a.north);
    \draw[exampleedge] (a.south)--(b.north);
    \draw[treeedge] (a.south)--(c.north);
    \draw[treeedge] (c.south)--(d.north);
  \end{scope}
  \node[font=\small,anchor=north] at (11.37,-.08)
    {inclusion tree};
\end{tikzpicture}
\space
\caption{A graph $G$ with a perfect matching $N_1$ (dashed), and
the tree $T$ of the regions of the $5$-cuts contained in $N_1$.}
\label{fig:five-cut-regions}
\end{figure}

Figure~\ref{fig:five-cut-regions} shows an example. The dots are the
$34$ vertices of $G$, the solid cycles are the cycles of $G-N_1$ (three
pentagons, two hexagons and a heptagon), and the dashed edges form
$N_1$. The $5$-cuts contained in $N_1$ are
exactly $\delta(S_1),\ldots,\delta(S_4)$, as one checks by going through
the unions of cycles. Since $\delta(S)=\delta(V(G)\setminus S)$, we
may choose any cycle of $G-N_1$ and take each $S_i$ to be the side
that does not contain it. Here we choose the top pentagon.

The hexagon and the heptagon of
$R_1=S_1\setminus(S_2\cup S_3)$ lie on the same side of each of these
four cuts, so they are equivalent. The cuts contained in $N_1$ that
separate them are larger, for instance the $6$ edges leaving the
hexagon and the $7$ edges leaving the heptagon. Any two other cycles
are separated by some $\delta(S_i)$; for example, $\delta(S_3)$ is the
only one separating the two hexagons. The five regions are therefore
$R_0,\ldots,R_4$ as marked in the figure.

The sets $S_1,\ldots,S_4$ are pairwise nested or disjoint
(they form a \emph{laminar family}). Indeed,
$S_4\subset S_3\subset S_1$ and $S_2\subset S_1$, while $S_2$ and $S_3$
are disjoint. On the right we draw the inclusion tree (the Hasse
diagram of $\{V(G),S_1,\ldots,S_4\}$ ordered by inclusion). The parent
of each $S_i$ is the smallest set in this family strictly containing
it. At each node, removing the sets of its children from its own set
leaves one region (the remaining vertices belong to precisely those
$S_i$ on the path from this node to the root, so none of the four
cuts separates them). Thus the region at the root $V(G)$ is
$R_0=V(G)\setminus S_1$, the pentagon we chose.

The edge above $S_i$ corresponds to $\delta(S_i)$. Deleting it leaves
two subtrees, and the regions in them form the two sides $S_i$ and
$V(G)\setminus S_i$. An edge of $N_1$ whose ends lie in different regions
therefore belongs to the cut of every tree edge on the path between
these regions. For example, the thick dashed edge joins $R_2$ to $R_0$
and lies in both $\delta(S_2)$ and $\delta(S_1)$, which correspond to
the two thick tree edges. The node $R_1$ has degree $3$, the node $R_3$
has degree $2$, and the leaves are pentagons.

In general, a tree whose nodes are sets of cycles of $G-N_1$ is said
to \emph{represent} a family of cuts if, for every tree edge, the
cycles at the nodes of the two components left by deleting the edge
form the two sides of a cut of the family. A \emph{branch} at a node
$v$ is the union of the cycles at the nodes of one component of the
tree after deleting $v$.

\begin{lemma}[Tree of regions]\label{lem:region-tree}
There is a tree whose nodes are the regions and that represents a
family of $5$-cuts contained in $N_1$.
\end{lemma}

\begin{proof}
Start with a single node holding all cycles of $G-N_1$.
At every stage each tree edge will represent a $5$-cut contained in
$N_1$. Whenever a node $v$ holds two inequivalent cycles $C$ and $C'$,
choose a $5$-cut $\delta(X)\subseteq N_1$ that separates them.
Before splitting $v$ along this cut,
we must make sure that we can reattach each branch at $v$ as a whole.
For this we need all the cycles of each branch to lie on the same side
of the cut.

There is one branch at $v$ for each tree edge incident with $v$.
At the first split there are no branches, so we can use the chosen cut
directly. In Figure~\ref{fig:split-node}(a) there are three branches,
and $\delta(X)$ separates the two cycles of the upper branch $B$.

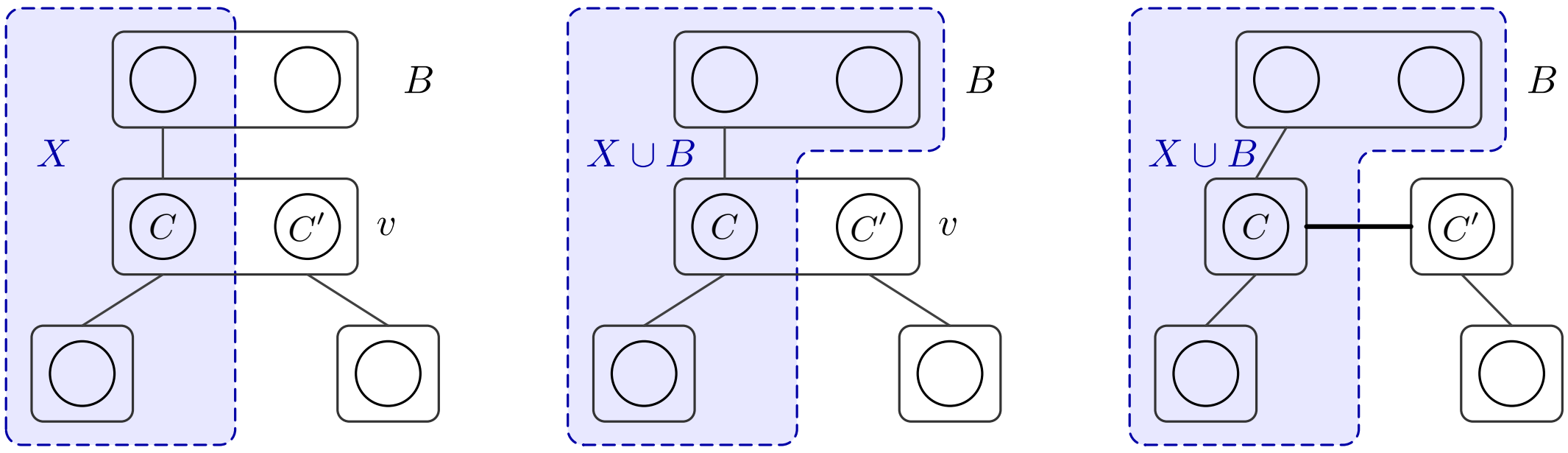
\begin{figure}[htbp]
\centering
\begin{tikzpicture}[
  x=1cm,y=1cm,font=\small,line cap=round,
  block/.style={draw=black!80,semithick,rounded corners=3pt},
  circuit/.style={circle,draw=black,semithick,minimum size=5.8mm,
                  inner sep=0pt,font=\footnotesize},
  link/.style={draw=black!75,semithick},
  side/.style={draw=blue!65!black,fill=blue!9,semithick,
               dash pattern=on 3pt off 2pt,rounded corners=4pt},
  tag/.style={text=blue!65!black,inner sep=0pt}
]
  \foreach \stage/\offset in {1/0,2/5.05,3/10.1}{
    \begin{scope}[xshift=\offset cm]
      \ifnum\stage=1
        \draw[side] (-2.06,-1.96) rectangle (0,1.96);
        \node[tag] at (-1.63,.66) {$X$};
      \else
        \draw[side] (-2.06,-1.96) -- (0,-1.96) -- (0,.68)
          -- (1.32,.68) -- (1.32,1.96) -- (-2.06,1.96) -- cycle;
        \node[tag] at (-1.40,.66) {$X\cup B$};
      \fi
      \draw[block] (-1.1,.89) rectangle (1.1,1.75);
      \node at (1.65,1.32) {$B$};
      \foreach \s in {-1,1}{
        \node[circuit] at (\s*.65,1.32) {};
        \draw[block] (\s*.92,-1.75) rectangle (\s*1.83,-.89);
        \node[circuit] at (\s*1.375,-1.32) {};
      }
      \ifnum\stage<3
        \draw[block] (-1.1,-.43) rectangle (1.1,.43);
        \node at (1.36,0) {$v$};
        \draw[link] (-.65,.43) -- (-.65,.89);
        \foreach \s in {-1,1}
          \draw[link] (\s*.65,-.43) -- (\s*1.375,-.89);
        \node[circuit] at (-.65,0) {$C$};
        \node[circuit] at (.65,0) {$C'$};
      \else
        \foreach \s in {-1,1}{
          \draw[block] (\s*.47,-.43) rectangle (\s*1.38,.43);
          \draw[link] (\s*.925,-.43) -- (\s*1.375,-.89);
        }
        \draw[link] (-.925,.43) -- (-.65,.89);
        \draw[very thick] (-.47,0) -- (.47,0);
        \node[circuit] at (-.925,0) {$C$};
        \node[circuit] at (.925,0) {$C'$};
      \fi
    \end{scope}
  }
  \node at (0,-2.31) {(a) $X$ splits $B$};
  \node at (5.05,-2.31) {(b) $X\cup B$ leaves $B$ intact};
  \node at (10.1,-2.31) {(c) Split $v$};
\end{tikzpicture}
\space
\caption{Each box is a tree node and each circle is a cycle of
$G-N_1$. Shading marks one side of the cut. From (a) to (b) this side
grows from $X$ to $X\cup B$ while the tree stays fixed. In (c) the
single box $v$ has become two boxes, one containing $C$ and the other
$C'$. The thick edge joining them represents $\delta(X\cup B)$.}
\label{fig:split-node}
\end{figure}

\emph{Uncrossing the cut.}
Suppose $\delta(X)$ splits a branch $B$ at $v$.
The tree edge attaching $B$ to $v$ represents the cut $\delta(B)$,
so $|\delta(B)|=5$.
In a cubic graph a set of vertices and its boundary have the same
parity. Thus $|B|$ is odd, so exactly one of $X\cap B$ and
$B\setminus X$ has odd size. Replacing $X$ by its complement if
necessary, we may assume that $|X\cap B|$ is odd.
We will replace $X$ by $X\cup B$,
as in Figure~\ref{fig:split-node}(a)--(b).

The set $X$ also has odd size (since $|\delta(X)|=5$).
Hence $|X\cup B|=|X|+|B|-|X\cap B|$ is odd.
Both $X\cap B$ and $X\cup B$ are unions of cycles of $G-N_1$.
The first is nonempty, and the second omits one of the two cycles at $v$.
Both boundaries therefore separate cycles and have odd size, so
each has size at least $5$.

Replacing $X$ and $B$ by their intersection and union cannot increase
the sum of their boundary sizes (submodularity). Indeed, an edge joining
$X\setminus B$ to $B\setminus X$ belongs to both original boundaries
and to neither new one. Every other edge is counted equally often
before and after the replacement. Thus
\[
 10\le|\delta(X\cap B)|+|\delta(X\cup B)|
 \le|\delta(X)|+|\delta(B)|=10.
\]

It follows that $\delta(X\cup B)$ is a $5$-cut contained
in $N_1$.
(Rajn\'ik~\cite[proof of Theorem~5.2]{rajnik-thesis}
and \v{R}ehulka~\cite[proof of Theorem~12]{rehulka-thesis}
use the same edge count to compare two crossing cuts of different sizes.)

Since $C$ and $C'$ lie at $v$, both are outside $B$,
so the new cut still separates them. It leaves $B$ intact and
does not change how any other branch is divided. Repeating this
operation at most once per branch gives the desired cut.

\emph{Splitting the node.}
Replace $v$ by two adjacent nodes and distribute the cycles at $v$
between them according to their side of the cut. Both nodes receive
at least one cycle, since the cut separates $C$ from $C'$.
Reattach each branch to the node on its side. In
Figure~\ref{fig:split-node}(c) the node containing $C$ receives two
branches and the one containing $C'$ receives one.
(For another example, contract the edge $R_1R_3$ in Figure~\ref{fig:five-cut-regions}.
Splitting the resulting node along $\delta(S_3)$ attaches $R_0$ and
$R_2$ to $R_1$ and $R_4$ to $R_3$, recovering the original tree.)
If no branch lies on one side of the cut, the new node on that side
is a leaf.

The new edge is now the only tree edge joining nodes on
opposite sides of the cut, so it represents this cut. Each old edge
represents the same cut as before the split, since the cycles on
the side away from $v$ have not changed.

We repeat this procedure as long as some $5$-cut contained
in $N_1$ separates two cycles at the same node. Each split adds one
node, and there can be at most as many nodes as there are cycles
of $G-N_1$, since each node holds at least one cycle.
Thus after finitely many splits the cycles at each node are pairwise
equivalent. Cycles at different nodes
are separated by the cut of any tree edge on the path between them.
Hence the nodes are exactly the regions.
\end{proof}

The tree need not be unique, because $5$-cuts contained in $N_1$
may cross. Two cuts $\delta(X)$ and $\delta(Y)$ \emph{cross} if the four
sets $X\cap Y$, $X\setminus Y$, $Y\setminus X$ and
$V(G)\setminus(X\cup Y)$ are all nonempty, that is, if no side of one
cut lies within a side of the other. Crossing is a property of the
sides, not of the edges: nested cuts may share edges, as $\delta(S_2)$
and $\delta(S_1)$ share the thick dashed edge in
Figure~\ref{fig:five-cut-regions}.

Suppose, for example, that there are four regions $A,B,C,D$
and that each cut shown below is a $5$-cut contained in $N_1$.
Then either of the following paths can serve as the tree of regions.
\[
\begin{tikzpicture}[baseline=-.5ex, every node/.style={inner sep=2pt}]
  \foreach \offset/\first/\second/\side in {0/A/C/{A\cup B},7.3/C/A/{B\cup C}}{
    \begin{scope}[xshift=\offset cm]
      \node (left) at (0,0) {$B$};
      \node (first) at (1.7,0) {$\first$};
      \node (second) at (4.1,0) {$\second$};
      \node (right) at (5.8,0) {$D$};
      \draw (left) -- node[above] {$\scriptstyle\delta(B)$} (first)
            -- node[above] {$\scriptstyle\delta(\side)$} (second)
            -- node[above] {$\scriptstyle\delta(D)$} (right);
    \end{scope}
  }
\end{tikzpicture}
\]
In both paths the first and last edges isolate $B$ and $D$,
respectively. The cuts represented by the two middle edges cross,
since the four intersections of their sides are precisely the four
regions $A,B,C,D$.
In Figure~\ref{fig:five-cut-regions} no two $5$-cuts contained in $N_1$
cross, and each of them is needed to separate some pair of regions,
so the inclusion tree is the only tree of regions.

To bound the number of vertices of $G$, we fix any tree $T$
of regions as in Lemma~\ref{lem:region-tree}.
Let $n_5$ and $n_{\mathrm{even}}$ count the edges on pentagons
and on even cycles of $G-N_1$, respectively.
Since each cycle has as many vertices as edges, $n_5$ and
$n_{\mathrm{even}}$ also count the vertices on the respective cycles.
Call an edge of $N_1$ \emph{internal} if both ends lie in the same
region. By the definition of regions, this happens precisely when
no $5$-cut contained in $N_1$ separates its ends.
Let $F$ be the set of internal edges.

For each region $R$, let $d$ be its degree in $T$ and $i$ the number
of internal edges in $R$. We write $|R|$ for the number of vertices
of $G$ in $R$.

\emph{Counting the edges in the $d$ cuts.}
Consider first $R_1$ in Figure~\ref{fig:five-cut-regions}.
Deleting $R_1$ from the tree on the right gives three branches,
$R_0$, $R_2$ and $R_3\cup R_4$. Each defines a $5$-cut in $G$.
In the drawing on the left, $R_1$ has $13$ vertices and $3$
internal edges. Thus $13-2\cdot3=7$ matching edges leave $R_1$,
each belonging to just one of these three cuts.
The four red dashed edges have their ends in
different branches. One joins $R_0$ to $R_2$, one joins $R_0$ to
$R_3$ and two join $R_2$ to $R_3$. Each belongs to the cuts of
both branches, so $3\cdot5=7+2\cdot4$.

In general, consider the $d$ branches at $R$.
The $i$ internal edges cover $2i$ vertices of $R$, so exactly
$|R|-2i$ edges of $N_1$ leave $R$. Each belongs to just one of the
$d$ cuts, namely the cut of the branch containing its other end.
Every other edge in these cuts has its ends in two different branches
and is counted twice, once for each branch. Thus $5d-(|R|-2i)$ is a
nonnegative even number, so
\begin{equation}\label{eq:region-size}
 |R|\le5d+2i\quad\text{and}\quad |R|\equiv d\pmod 2.
\end{equation}

For a region of degree $2$ the bound $|R|\le 10+2i$ can overestimate
its size. For example, $R_3$ in Figure~\ref{fig:five-cut-regions}
is a single hexagon with no internal edges, so the bound gives $10$
instead of $6$. If all cycles of such a region are even, we
can count its vertices directly using $n_{\mathrm{even}}$. We first
bound the number of remaining regions.

\begin{lemma}\label{lem:region-count}
Suppose that $T$ has at least two nodes. Let $Q$ be the set
of regions of degree $2$ in $T$ consisting entirely of even cycles.
Then
\[
 |V(T)|-|Q|\le 2\left(|F|+\frac{n_5}{5}\right)-2.
\]
\end{lemma}

\begin{proof}
We claim that every region $R\notin Q$ of degree $1$ or $2$ contains
an internal edge or a pentagon of $G-N_1$. Suppose $R$ has no internal
edge. By \eqref{eq:region-size}, $|R|\le5d$ and $|R|\equiv d\pmod 2$.
Every odd cycle of $G-N_1$ has length at least $5$, since the three edges leaving a
triangle would separate it from the cycles of another region,
contradicting cyclic $4$-connectivity.

If $d=1$, then $|R|$ is odd and at most $5$, so $R$ consists
of a single pentagon. If $d=2$, then $R$ contains an odd cycle since
$R\notin Q$. As $|R|$ is even, $R$ contains a second odd cycle.
Together they use at least $10$ vertices, and $|R|\le10$, so both
are pentagons. Since there are $|F|$ internal edges and $n_5/5$
pentagons of $G-N_1$, at most $|F|+n_5/5$ regions outside $Q$ have
degree $1$ or $2$.

To count the remaining regions, consider the sum
$\sum_R(d-2)=2|E(T)|-2|V(T)|=-2$. Each leaf contributes $-1$,
each node of degree $2$ contributes $0$ and each node of degree at
least $3$ contributes at least $1$. Thus the number of nodes of
degree at least $3$ is at most the number of leaves minus two.
Since all leaves lie outside $Q$, there are at most $|F|+n_5/5$
leaves. Summing over the two groups of regions outside $Q$ gives
\[
 |V(T)|-|Q|
 \le \underbrace{\left(|F|+\frac{n_5}{5}\right)}_{\text{degree $1$ or $2$}}
   + \underbrace{\left(|F|+\frac{n_5}{5}-2\right)}_{\text{degree at least $3$}}
 =2\left(|F|+\frac{n_5}{5}\right)-2.
\]
\end{proof}

\begin{lemma}\label{lem:five-cut-regions}
We have $|V(G)|\le4n_5+22|F|+n_{\mathrm{even}}$.
\end{lemma}

\begin{proof}
If there is only one region, every edge of $N_1$ is internal, so
$F=N_1$. Since $N_1$ is a perfect matching, $|V(G)|=2|N_1|=2|F|$,
which proves the bound in this case.

Now suppose there are at least two regions. Let $Q$ be as in
Lemma~\ref{lem:region-count}. All vertices of the regions in $Q$ are
counted in $n_{\mathrm{even}}$, so we use \eqref{eq:region-size}
only for the regions outside $Q$.
Omitting the regions in $Q$ from the degree sum of $T$
removes $2|Q|$ from $2|E(T)|$. Also, each edge of $F$ is internal
to exactly one region, so $\sum_R i=|F|$. Thus
\[
 \begin{aligned}
 |V(G)|&\le n_{\mathrm{even}}+\sum_{R\notin Q}(5d+2i)\\
 &\le n_{\mathrm{even}}+5\left(2|E(T)|-2|Q|\right)+2|F|\\
 &=n_{\mathrm{even}}+10\left(|V(T)|-1-|Q|\right)+2|F|,
 \end{aligned}
\]
since $T$ is a tree. By Lemma~\ref{lem:region-count},
\[
 \begin{aligned}
 |V(G)|&\le n_{\mathrm{even}}+10\left(2\left(|F|+\frac{n_5}{5}\right)-3\right)+2|F|\\
 &=4n_5+22|F|+n_{\mathrm{even}}-30.
 \end{aligned}
\]
\end{proof}

\paragraph{Counting pentagons.}
Let $H$ be the multigraph obtained from $G$ by contracting
each cycle of $G-N_1$ to a vertex. Thus $E(H)=N_1$. An edge of $N_1$
with both ends on the same cycle becomes a loop in $H$. The edges
joining the same two distinct cycles form a \emph{parallel class} in
$H$. Let $D$ consist of all loops and all but one edge of each
parallel class. Thus $H-D$ is simple.

\begin{lemma}\label{lem:pentagon-bound}
Let $N_1$ be a perfect matching of $G$ chosen so that the
$2$-factor $G-N_1$ has as few pentagons as possible. Then $n_5\le4|D|$.
\end{lemma}

\begin{proof}
The $2$-factor $G-N_1$ has $n_5/5$ pentagons, since $n_5$ counts
their edges. By our choice of $N_1$, every $2$-factor of $G$ has
at least this many pentagons.
We claim that there is a perfect matching $M$ with the following
properties.
\begin{enumerate}
 \renewcommand{\theenumi}{(\roman{enumi})}
 \renewcommand{\labelenumi}{\theenumi}
 \item\label{pent:break} $M$ contains two edges of every pentagon of the
 $2$-factor $G-N_1$.
 \item\label{pent:remain} The $2$-factor $G-M$ contains at most $4|D|/5$
 edges of $D$.
 \item\label{pent:new} Every pentagon of $G-M$ contains one or
 two edges of $N_1$.
\end{enumerate}

To prove the claim, take the random perfect matching $N_2$
from Section~\ref{sec:cc4-gain} with $h=0$. The zero weighting is admissible
for every $N_1$, so $N_2$ has marginals $x_2=z_2$, namely $1/5$ on
$N_1$ and $2/5$ elsewhere. For each pentagon of $G-N_1$, the expected
number of its edges in $N_2$ is $5\cdot 2/5=2$. Since a matching can
contain at most two edges of a pentagon, every value of $N_2$ satisfies
\ref{pent:break}.

Since $D\subseteq N_1$, each edge of $D$ lies outside $N_2$
with probability $4/5$. Hence
\[
 \mathbb E|D\setminus N_2|=\frac45|D|.
\]
We can therefore fix a value $M$ of $N_2$ that also satisfies
\ref{pent:remain}.
To see \ref{pent:new}, suppose that a pentagon of $G-M$
contains no edge of $N_1$. It would then be a pentagon of $G-N_1$,
so by \ref{pent:break} two of its edges would belong to $M$, a
contradiction. Since $N_1$ is a matching, it contains at most two
edges of any pentagon.

\medskip
When we contract the cycles of $G-N_1$, only the edges of
$N_1$ remain. By \ref{pent:new}, each pentagon of $G-M$ leaves one
or two edges in $H$. A single edge becomes a loop, since the other
four edges of the pentagon form a path in $G-N_1$. If two edges
remain, the two paths between them each contract to a vertex, so
the edges become parallel or both become loops. Since $H-D$ is
simple, in either case the pentagon contains an edge of $D$.

There are at least $n_5/5$ such pentagons. They are disjoint,
so they use distinct edges of $D\setminus M$. By \ref{pent:remain},
\[
 \frac{n_5}{5}\le |D\setminus M|\le\frac45|D|,
 \qquad\text{so}\qquad n_5\le4|D|.
\]
\end{proof}

\begin{lemma}\label{lem:quotient-bound}
There is an admissible weighting $h$ for $N_1$ satisfying $S(h)\ge |D|/2$.
\end{lemma}

\begin{proof}
We require zero vertex sums in $G$. For each parallel class
$P$ we add the equation $h(P)=0$, so the weights of its edges must
sum to $0$. If just one edge joins two cycles, its weight must be $0$.
If exactly two edges join them, the equation only requires their
weights to be negatives of each other.
The parallel classes correspond to the edges of $H-D$, so there are
$n/2-|D|$ class equations. With $n$ vertex-sum equations and $3n/2$
unknowns, the solution space has dimension at least $|D|$.
Its intersection with the cube $[-1,1]^{E(G)}$ is a polytope of the
same dimension, since the origin lies in the interior of the cube.
Choose a vertex $h$ of this polytope. Call an edge $e$
\emph{saturated} if $|h(e)|=1$. At least $|D|$ of the cube inequalities
must be tight at $h$, so at least $|D|$ edges are saturated.

Let $t(v)$ count the saturated edges incident with $v$.
Write $m_v$ for the edge of $N_1$ at $v$ and $e_v,f_v$ for the other
two edges. We claim that
\[
 t(v)\le 2\left(h(e_v)^2+h(f_v)^2\right).
\]
The three weights at $v$ sum to zero, so they cannot all be in
$\{-1,1\}$. Thus $t(v)\le2$. If $e_v$ or $f_v$ is saturated, the
right-hand side is at least $2$, proving the claim. The claim is
immediate if $t(v)=0$. If only $m_v$ is saturated, then
\[
 t(v)=1=h(m_v)^2=\left(h(e_v)+h(f_v)\right)^2
 \le 2\left(h(e_v)^2+h(f_v)^2\right).
\]

Summing over the vertices counts each saturated edge twice
on the left and each edge outside $N_1$ twice on the right. Hence
\[
 2|D|\le\sum_{v\in V(G)}t(v)
 \le 4\sum_{e\notin N_1}h(e)^2=4S(h).
\]

It remains to check admissibility. By construction, $h$ has zero vertex
sums and $|h(e)|\le1$ for every edge $e$. For any cut $K\subseteq N_1$,
each cycle of $G-N_1$ lies wholly on one side. Thus $K$ consists of
the parallel classes joining cycles on opposite sides. Each has sum
$0$, so $h(K)=0$ for all such cuts, proving
condition~\ref{cond:cc4-matching-cuts}. Finally, replacing $h$ by $-h$ if necessary ensures
$h(N_1)\le0$ and preserves the other conditions and $S(h)$.
\end{proof}

We now construct a second weighting by alternating signs
on cycles of $G-N_1$. Recall that $F$ consists of the edges of $N_1$
that belong to no $5$-cut contained in $N_1$.

\begin{lemma}\label{lem:alternating-weighting}
Let $F_{\mathrm{odd}}$ be the set of edges of $F$ joining distinct
odd cycles of $G-N_1$. There is an admissible weighting $h$ for $N_1$
satisfying
\[
 S(h)\ge n_{\mathrm{even}}+\frac{|F_{\mathrm{odd}}|}{4}.
\]
\end{lemma}

\begin{proof}
On each even cycle of $G-N_1$ alternate the weights $+1$
and $-1$. To pair some of the odd cycles, choose a maximal matching
in the subgraph of $H$ formed by the edges of $F_{\mathrm{odd}}$.
Each selected edge pairs the two odd cycles of $G-N_1$ containing
its endpoints. Since each cycle corresponds to a vertex of $H$, no
two selected edges have endpoints on the same cycle of $G-N_1$.

Give each selected edge weight $-1$. On each paired cycle
alternate $+1/2$ and $-1/2$, starting and ending with $+1/2$ at the
endpoint of the selected edge. Give weight $0$ to all other edges,
including those on unpaired odd cycles. Figure~\ref{fig:odd-cycle-weighting}
illustrates the resulting weighting $h$.

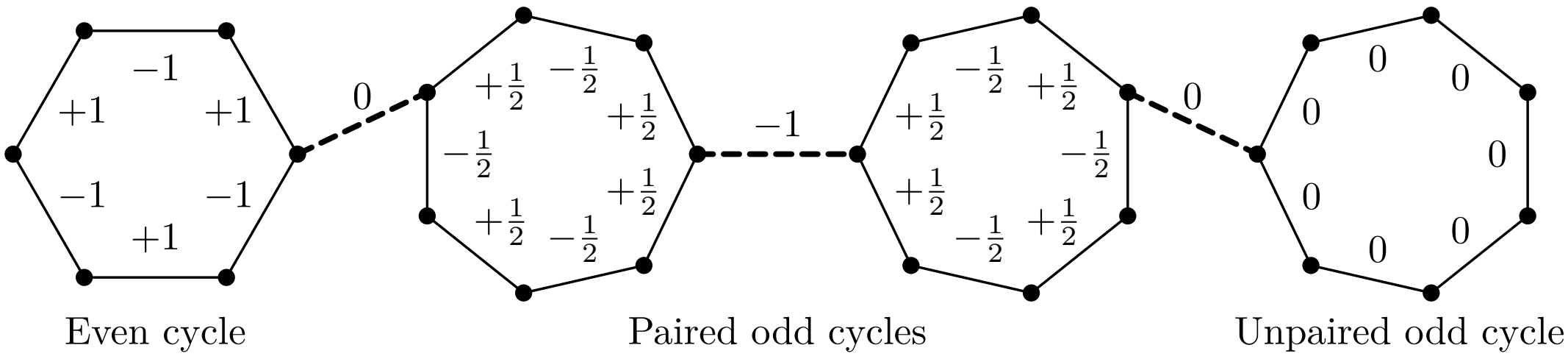
\begin{figure}[htbp]
\centering
\begin{tikzpicture}[
  x=1cm,y=1cm,font=\small,line cap=round,
  vertex/.style={circle,fill=black,inner sep=1.55pt},
  circuit/.style={draw=black,line width=.65pt},
  matching/.style={draw=black,line width=1.45pt,dash pattern=on 4pt off 2.7pt},
  weight/.style={inner sep=0pt},
  title/.style={font=\small}
]
  \def\rad{1.28}
  \foreach \name/\cx/\dir/\length in {E/0/1/6,L/3.6/1/7,R/7.6/-1/7,U/11.2/-1/7}{
    \pgfmathtruncatemacro{\last}{\length-1}
    \foreach \i in {0,...,\last}{
      \pgfmathsetmacro{\ang}{360*\i/\length}
      \coordinate (\name\i) at ({\cx+\dir*\rad*cos(\ang)},{\rad*sin(\ang)});
    }
    \foreach \i in {0,...,\last}{
      \pgfmathtruncatemacro{\j}{mod(\i+1,\length)}
      \draw[circuit] (\name\i)--(\name\j);
    }
  }
  \draw[matching] (E0)--(L3) node[midway,above=3pt,weight] {$0$};
  \draw[matching] (L0)--(R0) node[midway,above=3pt,weight] {$-1$};
  \draw[matching] (R3)--(U0) node[midway,above=3pt,weight] {$0$};
  \foreach \i in {0,...,5}{
    \node[vertex] at (E\i) {};
    \pgfmathtruncatemacro{\parity}{mod(\i,2)}
    \node[weight] at ({60*\i+30}:.76) {$\ifnum\parity=0 +1\else -1\fi$};
  }
  \foreach \i in {0,...,6}{
    \foreach \name in {L,R,U} \node[vertex] at (\name\i) {};
    \pgfmathsetmacro{\ang}{360*(\i+.5)/7}
    \pgfmathtruncatemacro{\parity}{mod(\i,2)}
    \foreach \cx/\dir in {3.6/1,7.6/-1}{
      \node[weight] at ({\cx+\dir*.78*cos(\ang)},{.78*sin(\ang)})
        {$\ifnum\parity=0 +\else -\fi\tfrac12$};
    }
    \node[weight] at ({11.2-.88*cos(\ang)},{.88*sin(\ang)}) {$0$};
  }
  \node[title] at (0,-1.62) {Even cycle};
  \node[title] at (5.6,-1.62) {Paired odd cycles};
  \node[title] at (11.2,-1.62) {Unpaired odd cycle};
\end{tikzpicture}
\space
\caption{The weighting $h$. Thick dashed edges belong to
$N_1$. The selected edge pairs the two middle cycles and has weight
$-1$. Unselected edges of $N_1$ have weight $0$.}
\label{fig:odd-cycle-weighting}
\end{figure}

At each endpoint of a selected edge the three weights sum to
$1/2+1/2-1=0$. At every other vertex the two cycle weights cancel
and the matching edge has weight $0$. All weights have absolute value
at most $1$, and all weights on $N_1$ are nonpositive.
In particular, $h(N_1)\le0$ and $h(K)\le0$ for every cut
$K\subseteq N_1$. If $|K|=5$, then $K$ contains no edge of $F$ by
the definition of $F$. All selected edges belong to
$F_{\mathrm{odd}}\subseteq F$, so every edge of $K$ is unselected
and has weight $0$. Thus $h(K)=0$ as required by
condition~\ref{cond:cc4-matching-cuts}, and $h$ is admissible.

In $G$, every edge of $F_{\mathrm{odd}}$ has an endpoint on a paired
cycle, since otherwise we could add it to our matching in $H$.
For each edge of $F_{\mathrm{odd}}$ choose one such endpoint in $G$.
Several chosen vertices may lie on the same cycle, but they are
distinct because no two edges of the perfect matching $N_1$ share a
vertex in $G$. The paired cycles therefore have at least
$|F_{\mathrm{odd}}|$ vertices and hence at least
$|F_{\mathrm{odd}}|$ edges. Each of these edges contributes
$1/4$ to $S(h)$, and each of the $n_{\mathrm{even}}$ edges on even
cycles contributes $1$. This gives the required bound.
\end{proof}

\begin{proof}[Proof of Lemma~\ref{lem:large-perturbation}]
Let $h_1$ and $h_2$ be the admissible weightings given by
Lemmas~\ref{lem:quotient-bound} and~\ref{lem:alternating-weighting},
respectively. Thus
\[
 |D|\le2S(h_1)\qquad\text{and}\qquad
 n_{\mathrm{even}}+\frac{|F_{\mathrm{odd}}|}{4}\le S(h_2).
\]

Recall that $F_{\mathrm{odd}}$ consists of the edges of $F$
joining two distinct odd cycles of $G-N_1$. Every other edge of $F$
is a loop in $H$ (both endpoints lie on the same cycle of $G-N_1$)
or has at least one endpoint on an even cycle of $G-N_1$.
All loops belong to $D$. The even cycles have $n_{\mathrm{even}}$
vertices in total, each incident with just one edge of $N_1$.
Hence at most $n_{\mathrm{even}}$ matching edges have an endpoint
on an even cycle, and
\[
 |F|\le |D|+n_{\mathrm{even}}+|F_{\mathrm{odd}}|.
\]
We substitute this bound and $n_5\le4|D|$ from
Lemma~\ref{lem:pentagon-bound} into the inequality of
Lemma~\ref{lem:five-cut-regions}.
To use the bound on $S(h_2)$ in the second line, we increase the
coefficient of $n_{\mathrm{even}}$ from $23$ to $88$.
Thus
\begin{align*}
 n&\le4n_5+22|F|+n_{\mathrm{even}}
   \le38|D|+23n_{\mathrm{even}}+22|F_{\mathrm{odd}}|\\
  &\le38|D|+88\left(n_{\mathrm{even}}+\frac{|F_{\mathrm{odd}}|}{4}\right)
   \le38|D|+88S(h_2)\\
  &\le76S(h_1)+88S(h_2)
   \le164\max\{S(h_1),S(h_2)\}.
\end{align*}
\end{proof}

\section{Circular compositions of multipoles}
\label{sec:framework}

The constructions below use standard multipole operations. We do not
know whether the interval endpoints can be lowered; our searches,
assisted by the AI models available in autumn 2026, found no
improvement.

The supplement~\cite{defect-ratio-supplement} gives labelled graphs
and attaining matching triples
for the smallest positive-defect members of the four families. Its
scripts check the girth, cyclic connectivity and defect of these
examples and replay the local matching and cut calculations. For the
family at cyclic connectivity~$6$, the finite cut checks are encoded
as SAT instances. A checker then turns the LRAT refutations produced by CaDiCaL into Lean
proofs using Mathlib's \texttt{FromLRAT}.

We follow the multipole terminology of Maz\'ak, Rajn\'ik and
\v{S}koviera~\cite{morphology}. A \emph{dangling edge} has an end
incident with a vertex and a free end, called a \emph{semiedge}.
A $k$-pole has $k$ semiedges. We group the semiedges into
\emph{connectors}, with each semiedge in exactly one connector.
We specify an order within a connector when needed. A junction
joins two semiedges to form an edge. A junction of two equally sized
ordered connectors joins their semiedges in corresponding positions.
The \emph{end-vertices} of a multipole are the vertices incident with
its dangling edges.

\paragraph{Three perfect matchings as $3$-PM-labellings.}
A perfect matching of a multipole is a set of edges containing exactly
one edge incident with each vertex. A \emph{$3$-PM-labelling} assigns to each edge a subset
of $\{1,2,3\}$, with each index appearing in exactly one label at each
vertex. For each index $i$, the edges whose labels contain $i$ form
the $i$th perfect matching. Conversely, three perfect matchings give a $3$-PM-labelling by
recording the indices of the matchings containing each edge.
An edge with empty label is \emph{uncovered}, so for a cubic graph
$G$, the defect $\df(G)$ is the least number of uncovered edges
over all $3$-PM-labellings.

The \emph{boundary labelling} on an ordered connector is the tuple of labels
of its dangling edges, in connector order.

\paragraph{Joining blocks.}
A \emph{block} is a connected cubic multipole with at least $1$ vertex,
whose semiedges form two equally sized ordered connectors, called left and
right. We join the right connector of each block to the left connector of
the next, including at closure.
The result is the \emph{circular composition} of the blocks; for a
circular word $W$ whose letters are blocks, we denote it by $G(W)$.
All blocks in a composition have the same connector size. Each junction
edge is assigned to the preceding block. Thus the
\emph{assigned edges} of a block are its edges and right dangling edges,
and every edge of the composed graph is assigned exactly once. A block
with $n$ vertices has $3n/2$ assigned edges. $3$-PM-labellings
are compatible at a junction if the two dangling edges at each pair of
joined semiedges have the same label.

For a multipole $H$ and $S\subseteq V(H)$, the \emph{boundary}
$\partial_H S$ consists of the edges with exactly one end in $S$
and the dangling edges incident with $S$. A \emph{strip} is a
consecutive sequence of blocks joined internally and left open at
both ends.

\begin{lemma}[Small cuts]\label{lem:composition-cuts}
Let $G$ be a circular composition of bridgeless blocks with $m$ edges
at each junction. Suppose each block contains $m$ pairwise
edge-disjoint paths between its left and right connectors, using
distinct dangling edges at each end.

Let $k$ be a positive integer with $k\le 2m$, and let
$t=\lfloor(k-1)/2\rfloor$. Suppose the composition has more than $t$
blocks and that, in every strip $H$ of at most $t$ blocks,
\[
 |\partial_H S|\ge k\qquad
 \text{for every $S\subseteq V(H)$ such that $H[S]$ contains a cycle}.
\]
Then $G$ is cyclically $k$-connected.
\end{lemma}

\begin{proof}
Let $K$ be a cut of $G$ with fewer than $k$ edges. We show that
one side induces a forest. A block is \emph{split} by $K$ if it has
vertices on both sides, and \emph{intact} otherwise. Each split
block contributes at least $2$ of its edges to $K$, since the block
is bridgeless. Thus at most $t$ blocks are split and at least one
is intact.

Suppose two intact blocks lie on opposite sides of $K$. From the
first block we can reach the second by following successive blocks
in either direction around the circular word. In either direction,
start with the $m$ edges of the first junction. In each intermediate
block, the given paths pair the $m$ entering dangling edges with
the $m$ leaving ones. Joining these paths at the junctions gives
$m$ edge-disjoint paths from the first intact block to the second.
The two directions share no intermediate block or junction,
so the resulting $2m$ paths are edge-disjoint. Each uses an edge
of $K$, which gives $|K|\ge2m\ge k$, a contradiction. Hence all
intact blocks lie on the same side of $K$.

Every vertex on the other side lies in a split block. Group the
split blocks into maximal consecutive sequences in the circular
word. Each sequence is a strip $H$ of at most $t$ blocks. Let $S$
consist of all vertices of $H$ on that side of $K$. An edge of
$\partial_H S$ has one end in $S$ and the other in $V(H)\setminus S$,
so it belongs to $K$. Each dangling edge in $\partial_H S$ corresponds to a
junction edge in $K$, since its other end in $G$ lies in an
intact block on the opposite side. Thus $|\partial_H S|\le |K|<k$,
so $H[S]$ is a forest by the strip condition. Intact blocks
separate the strips, so there are no edges between them. Thus
the whole side induces a forest.
\end{proof}

Each of our constructions depends on two integer parameters and ends
with the same calculation, which we record here.

\begin{lemma}[Interpolation]\label{lem:interpolation}
Let $\alpha$, $\beta$ and $\delta$ be positive integers and let
$\mathcal G$ be a class of cubic graphs. Suppose that for all integers
$a\ge1$ and $b\ge0$, infinitely many graphs $G\in\mathcal G$ satisfy
\[
 m_3(G)=1-\frac{\delta a}{\alpha a+\beta b}.
\]
Then every rational in $[1-\delta/\alpha,1)$ equals $m_3(G)$ for
infinitely many graphs $G\in\mathcal G$.
\end{lemma}

\begin{proof}
Let $p$ and $q$ be positive integers with $1-\delta/\alpha\le p/q<1$.
Take
\[
 a=\beta(q-p),\qquad b=\alpha p-(\alpha-\delta)q.
\]
Since $p<q$ and $p/q\ge1-\delta/\alpha$, we have $a\ge1$ and $b\ge0$.
Then $\alpha a+\beta b=\beta\delta q$ and $\delta a=\beta\delta(q-p)$,
so the displayed value is $p/q$.
\end{proof}

\section{From a point to an interval at cyclic connectivity 3}
\label{sec:cc3}

We show that a single value $m_3(B)$ attained by a $3$-edge-connected
cubic graph $B$ yields the whole interval $[m_3(B),1)$ at cyclic
connectivity $3$. The idea is to build a graph $G$ whose edge set is
partitioned into copies of the edge sets of given graphs
$B_1,\ldots,B_h$ in such a way that the defect is additive, that is,
$\df(G)=\sum_i\df(B_i)$. Then $m_3(G)$ is the average of the values
$m_3(B_i)$ weighted by the numbers of edges. Mixing copies of $B$ with
copies of a $3$-edge-colourable graph gives every rational between
$m_3(B)$ and $1$.

\paragraph{Construction.}
Let $h\ge4$ be even. The prism $C_h\mathbin\square K_2$ consists of two
$h$-cycles, its \emph{rims}, with a \emph{rung} joining each pair
of corresponding vertices. It is bipartite; let $X=\{x_1,\ldots,x_h\}$
and $Y$ be its bipartition classes. Colour the rungs by $3$ and the
edges of each rim alternately by $1$ and $2$, so that every vertex is
incident with one edge of each colour.

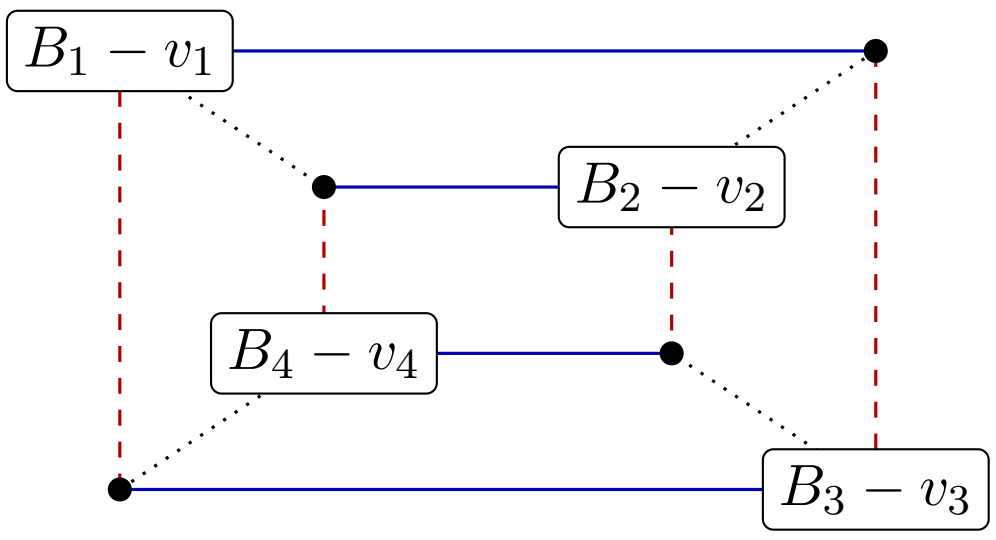
\begin{figure}[ht]
\centering
\begin{tikzpicture}[
  piece/.style={draw,rounded corners=2pt,fill=white,inner sep=3pt},
  vertex/.style={circle,fill=black,inner sep=1.6pt},
  rimone/.style={blue!70!black,semithick},
  rimtwo/.style={red!70!black,semithick,dashed},
  rung/.style={black,semithick,dotted}
]
  \coordinate (a0) at (-2.5,1.45);
  \coordinate (a1) at (2.5,1.45);
  \coordinate (a2) at (2.5,-1.45);
  \coordinate (a3) at (-2.5,-1.45);
  \coordinate (b0) at (-1.15,0.55);
  \coordinate (b1) at (1.15,0.55);
  \coordinate (b2) at (1.15,-0.55);
  \coordinate (b3) at (-1.15,-0.55);
  \foreach \rim in {a,b} {
    \draw[rimone] (\rim0)--(\rim1) (\rim2)--(\rim3);
    \draw[rimtwo] (\rim1)--(\rim2) (\rim3)--(\rim0);
  }
  \foreach \i in {0,1,2,3} {
    \draw[rung] (a\i)--(b\i);
  }
  \foreach \position/\i in {a0/1,b1/2,a2/3,b3/4} {
    \node[piece] at (\position) {$B_\i-v_\i$};
  }
  \foreach \position in {b0,a1,b2,a3} {
    \node[vertex] at (\position) {};
  }
\end{tikzpicture}
\space
\caption{Vertex substitution on $C_4\mathbin\square K_2$.}
\label{fig:prism-substitution}
\end{figure}

For each $i$, choose a $3$-edge-connected cubic graph $B_i$ and a
vertex $v_i$ of $B_i$. Deleting $v_i$ leaves the \emph{piece}
$B_i-v_i$ with three dangling edges. Replace $x_i$ by this piece,
joining its three semiedges in a chosen order to those left by deleting
$x_i$ from the prism (Figure~\ref{fig:prism-substitution}). Let $G$ be the
graph obtained by replacing every vertex of $X$. Each resulting
\emph{joining edge} links a piece to a vertex of $Y$ and inherits the
colour of the prism edge it replaces. The three joining edges of the
$i$th piece correspond to the three edges of $B_i$ at $v_i$, and they
have three different colours.
Together with the edges of the piece they form a copy of $E(B_i)$ in
$G$. Every edge of $G$ lies in exactly one of these copies, so
$|E(G)|=\sum_i|E(B_i)|$.

\paragraph{Perfect matchings.}
Let $M$ be a perfect matching of $G$. Each piece has an odd number of
vertices, so $M$ contains at least one of its joining edges. On the
other hand, every edge at a vertex of $Y$ is a joining edge, so $M$
contains exactly $|Y|=h$ joining edges. Hence $M$ contains exactly one
joining edge of each piece, and the edges of $M$ in the copy of
$E(B_i)$ form a perfect matching of $B_i$.

We call three perfect matchings of a cubic graph $B$ an \emph{optimal
triple} if they leave exactly $\df(B)$ edges uncovered.

\begin{lemma}[Additivity of defect]\label{lem:cc3-additivity}
Suppose that for each $i$ there is an optimal triple of $B_i$ that
covers all three edges at $v_i$. Then $\df(G)=\sum_i\df(B_i)$.
\end{lemma}

\begin{proof}
Three perfect matchings of $G$ give three perfect matchings of each
$B_i$, which leave at least $\df(B_i)$ edges in the copy of $E(B_i)$
uncovered. These copies are pairwise disjoint, so
$\df(G)\ge\sum_i\df(B_i)$.

For the converse, take such a triple in each $B_i$. The copies of its
three matchings in $G$ use joining edges of three different colours.
For each colour, take the union of the copies that use a joining edge
of that colour. The union contains exactly one edge incident with
each vertex of each piece and exactly one joining edge incident
with each vertex of $Y$.
This gives a perfect matching of $G$ for each colour. Since each local
matching is used once, the three matchings of $G$ leave exactly
$\sum_i\df(B_i)$ edges uncovered.
\end{proof}

\begin{theorem}\label{thm:cc3-interpolation}
Let $B$ and $C$ be $3$-edge-connected cubic graphs, and suppose that
$C$ is $3$-edge-colourable. Every rational in $[m_3(B),1)$ equals
$m_3(G)$ for infinitely many cubic graphs $G$ of cyclic connectivity $3$
obtained by the construction above using pieces $B-v$ and $C-w$ for
some $v\in V(B)$ and $w\in V(C)$.
\end{theorem}

\begin{proof}
If $B$ is $3$-edge-colourable, then $m_3(B)=1$ and the interval is
empty. Assume therefore that $\df(B)>0$.

Take an optimal triple of $B$. Suppose that at every vertex of $B$
the matchings in the triple use at most $2$ different edges. Then every
vertex is incident with an uncovered edge, so at least $|V(B)|/2=|E(B)|/3$ edges
are uncovered and $m_3(B)\le2/3$, contrary to the bound
$27/35$~\cite{kaiser}. Hence there is a vertex $v$ of $B$ at which the
three matchings use three different edges. The colour classes of a
proper $3$-edge-colouring of $C$ form an optimal triple that covers
all three edges at any vertex $w$ of $C$.

Let $a\ge2$ and $b\ge0$ be integers. Construct $G$ with $h=2(a+b)$
from $2a$ copies of $B-v$ and $2b$ copies of $C-w$, with any order
of attachment at each piece. The graph $G$
is cubic and has cyclic connectivity $3$: it is $3$-edge-connected,
which is easily proved by
finding three edge-disjoint paths between any two vertices and applying
Menger's theorem, and the three joining edges of any piece form a
cycle-separating cut. Since $|E(G)|=2(a|E(B)|+b|E(C)|)$,
Lemma~\ref{lem:cc3-additivity} gives
\[
 m_3(G)=1-\frac{a\,\df(B)}{a|E(B)|+b|E(C)|}.
\]
This value does not change when $a$ and $b$ are multiplied by a common
positive integer, so for all integers $a\ge1$ and $b\ge0$ it is
attained by graphs of unbounded order. Since
$m_3(B)=1-\df(B)/|E(B)|$, Lemma~\ref{lem:interpolation} with
$\delta=\df(B)$, $\alpha=|E(B)|$ and $\beta=|E(C)|$ completes the proof.
\end{proof}

\begin{corollary}\label{thm:cc3interval}
Every rational in $[4/5,1)$ equals $m_3(G)$ for infinitely many cubic
graphs $G$ of girth $5$ and cyclic connectivity $3$.
\end{corollary}

\begin{proof}
Apply Theorem~\ref{thm:cc3-interpolation} to the Petersen graph, which
is $3$-edge-connected and has $m_3=4/5$~\cite{kaiser}, and the Heawood
graph, which is $3$-edge-connected, cubic and bipartite and has girth $6$.
Each Petersen piece retains a pentagon, and a cycle using joining edges
has length at least $10$, since it passes through at least $2$ pieces,
each passage using $2$ joining edges and a path of length at least $3$
between neighbours of the deleted vertex.
\end{proof}

\section{Cyclic connectivity 4}
\label{sec:cc4}

\begin{figure}[ht]
\centering
\begin{tikzpicture}[x=0.97cm,y=0.97cm,line cap=round,line join=round,>=latex,
  qv/.style={circle,fill=black,inner sep=1.25pt},
  rail tie/.style={black!85,line width=0.45pt},
  uncovered/.style={black,line width=0.9pt,
    postaction={decorate,decoration={markings,
      mark=between positions 3pt and -3pt step 4pt with {
        \draw[rail tie] (0,-2pt)--(0,2pt);}}}},
  mone/.style={red!85!black,line width=1.05pt},
  mtwo/.style={blue!80!black,line width=0.95pt,
    dash pattern=on 4pt off 2pt},
  mthree/.style={green!50!black,line width=0.95pt,
    dash pattern=on 0.25pt off 2pt},
  freeend/.style={circle,draw=black!70,fill=white,inner sep=1.1pt},
  paneltitle/.style={font=\small\bfseries,text=black!90}
]

\begin{scope}[shift={(-7.3,1.4)},scale=0.6]
  \node[paneltitle] at (0,3.8) {(a) Neutral $4$-pole $N_4$};

  \coordinate (v4) at (-1.5,1.5);
  \coordinate (v3) at (0,1.5);
  \coordinate (v2) at (1.5,1.5);
  \coordinate (v7) at (1.5,0);
  \coordinate (v5) at (1.5,-1.5);
  \coordinate (v8) at (0,-1.5);
  \coordinate (v6) at (-1.5,-1.5);
  \coordinate (v9) at (-1.5,0);
  \coordinate (d4) at (-2.25,2.25);
  \coordinate (d5) at (2.25,-2.25);
  \coordinate (d2) at (2.25,2.25);
  \coordinate (d6) at (-2.25,-2.25);

  \draw[mone] (d4)--(v4) (d5)--(v5) (v2)--(d2) (v6)--(d6);
  \draw[mone] (v3)--(v8);
  \draw[mtwo] (v2)--(v3) (v4)--(v9) (v5)--(v7) (v6)--(v8);
  \draw[mthree] (v2)--(v7) (v3)--(v4) (v5)--(v8) (v6)--(v9);
  \draw[white,line width=3pt] (v7)--(v9);
  \draw[mone] (v7)--(v9);

  \foreach \p in {v4,v3,v2,v7,v5,v8,v6,v9} {\node[qv] at (\p) {};}
\foreach \p in {d4,d5,d2,d6} {\node[freeend,draw=blue] at (\p) {};}
  \node[font=\scriptsize,above left=1pt] at (d4) {$\ell_1$};
  \node[font=\scriptsize,below right=1pt] at (d5) {$\ell_2$};
  \node[font=\scriptsize,above right=1pt] at (d2) {$r_1$};
  \node[font=\scriptsize,below left=1pt] at (d6) {$r_2$};
\end{scope}

\node[paneltitle,align=center] at (0,5.4)
  {(b) The $4$-pole $Q$};

\coordinate (n0four)  at (-0.9,4.1);  
\coordinate (n0three) at (0,4.1);    
\coordinate (n0two)   at (0.9,4.1);  
\coordinate (n0seven) at (0.9,3.2);  
\coordinate (n0five)  at (0.9,2.3);  
\coordinate (n0eight) at (0,2.3);   
\coordinate (n0six)   at (-0.9,2.3); 
\coordinate (n0nine)  at (-0.9,3.2); 
\draw[mtwo] (n0two)--(n0seven) (n0three)--(n0eight)
  (n0six)--(n0nine);
\draw[mone] (n0four)--(n0nine) (n0two)--(n0three)
  (n0five)--(n0seven) (n0six)--(n0eight);
\draw[mthree] (n0three)--(n0four) (n0five)--(n0eight);
\node[font=\scriptsize\bfseries,inner sep=1pt] at (0,4.65) {$N_4^{(0)}$};

\coordinate (n1two)   at (-4.4,1.45);  
\coordinate (n1three) at (-3.5,1.45);  
\coordinate (n1four)  at (-2.6,1.45);  
\coordinate (n1nine)  at (-2.6,0.55);  
\coordinate (n1six)   at (-2.6,-0.35); 
\coordinate (n1eight) at (-3.5,-0.35); 
\coordinate (n1five)  at (-4.4,-0.35); 
\coordinate (n1seven) at (-4.4,0.55);  
\draw[mthree] (n1two)--(n1three);
\draw[mtwo] (n1two)--(n1seven) (n1six)--(n1nine);
\draw[mone] (n1six)--(n1eight);
\draw[mone] ($(n1three)!0.85pt!90:(n1four)$) -- ($(n1four)!0.85pt!-90:(n1three)$);
\draw[mtwo] ($(n1three)!0.85pt!-90:(n1four)$) -- ($(n1four)!0.85pt!90:(n1three)$);
\draw[mtwo] ($(n1five)!0.85pt!90:(n1eight)$) -- ($(n1eight)!0.85pt!-90:(n1five)$);
\draw[mthree] ($(n1five)!0.85pt!-90:(n1eight)$) -- ($(n1eight)!0.85pt!90:(n1five)$);
\node[font=\scriptsize\bfseries,inner sep=1pt] at (-3.5,2.1) {$N_4^{(1)}$};

\coordinate (n2four)  at (2.6,1.45);  
\coordinate (n2three) at (3.5,1.45);  
\coordinate (n2two)   at (4.4,1.45);  
\coordinate (n2seven) at (4.4,0.55);  
\coordinate (n2five)  at (4.4,-0.35); 
\coordinate (n2eight) at (3.5,-0.35); 
\coordinate (n2six)   at (2.6,-0.35); 
\coordinate (n2nine)  at (2.6,0.55);  
\draw[mthree] (n2two)--(n2seven) (n2six)--(n2nine);
\draw[mtwo] (n2two)--(n2three);
\draw[mone] (n2six)--(n2eight);
\draw[mone] ($(n2three)!0.85pt!90:(n2four)$) -- ($(n2four)!0.85pt!-90:(n2three)$);
\draw[mthree] ($(n2three)!0.85pt!-90:(n2four)$) -- ($(n2four)!0.85pt!90:(n2three)$);
\draw[mtwo] ($(n2eight)!0.85pt!90:(n2five)$) -- ($(n2five)!0.85pt!-90:(n2eight)$);
\draw[mthree] ($(n2eight)!0.85pt!-90:(n2five)$) -- ($(n2five)!0.85pt!90:(n2eight)$);
\node[font=\scriptsize\bfseries,inner sep=1pt] at (3.5,2.1) {$N_4^{(2)}$};

\coordinate (t4)  at (-1.1,0.6);
\coordinate (t2)  at (0,0.6);
\coordinate (t24) at (1.1,0.6);
\coordinate (t10) at (-1.6,1.45);
\coordinate (t5)  at (-1.6,-0.3);
\coordinate (t25) at (1.6,1.45);
\coordinate (t7)  at (1.6,-0.3);
\coordinate (t9)  at (0,-1.45);
\draw[mtwo] (t4)--(t2) (t24)--(t7);
\draw[mone] (t4)--(t10) (t24)--(t25);
\draw[mthree] (t2)--(t24) (t4)--(t5);

\draw[mtwo] (n0four)--(t10) (n0five)--(t5);
\draw[mthree] (n0two)--(t25) (n0six)--(t7);
\draw[mthree] (n1four)--(t10);
\draw[mone] (n1five) .. controls (-4.8,-0.9) and (-2.4,-1.0) .. (t5);
\draw[mtwo] (n2four) .. controls (2.3,2.0) and (1.6,2.0) .. (t25);
\draw[mone] (n2five) .. controls (4.8,-0.9) and (2.4,-1.0) .. (t7);
\draw[mthree] (n1six) .. controls (-2.3,-0.8) and (-1.0,-1.45) .. (t9);
\draw[mtwo] (n2six) .. controls (2.3,-0.8) and (1.0,-1.45) .. (t9);

\coordinate (free2)  at (0,0.0);
\coordinate (free9)  at (0,-1.95);
\coordinate (free20) at (-5.2,1.8);
\coordinate (free30) at (5.2,1.8);
\draw[mone] (t2)--(free2) (t9)--(free9) (n1two)--(free20) (n2two)--(free30);

\draw[uncovered] (n1three)--(n1eight);
\draw[uncovered] (n2three)--(n2eight);
\draw[uncovered] (n2four)--(n2nine);
\draw[uncovered] (n1four)--(n1nine);
\draw[uncovered] (n1five)--(n1seven);
\draw[uncovered] (n2five)--(n2seven);

\draw[white,line width=3.2pt] (n0nine)--(n0seven);
\draw[mthree] (n0nine)--(n0seven);
\draw[white,line width=3.2pt] (n1nine)--(n1seven);
\draw[mone] ($(n1nine)!0.85pt!90:(n1seven)$) -- ($(n1seven)!0.85pt!-90:(n1nine)$);
\draw[mthree] ($(n1nine)!0.85pt!-90:(n1seven)$) -- ($(n1seven)!0.85pt!90:(n1nine)$);
\draw[white,line width=3.2pt] (n2nine)--(n2seven);
\draw[mone] ($(n2nine)!0.85pt!90:(n2seven)$) -- ($(n2seven)!0.85pt!-90:(n2nine)$);
\draw[mtwo] ($(n2nine)!0.85pt!-90:(n2seven)$) -- ($(n2seven)!0.85pt!90:(n2nine)$);
\draw[white,line width=3.2pt] (n0five)--(t5);
\draw[mtwo] (n0five)--(t5);

\draw[mone] (-3.35,-2.86)--(-2.85,-2.86);
\node[font=\scriptsize,anchor=west] at (-2.75,-2.86) {$M_1$};
\draw[mtwo] (-1.6,-2.86)--(-1.1,-2.86);
\node[font=\scriptsize,anchor=west] at (-1.0,-2.86) {$M_2$};
\draw[mthree] (0.15,-2.86)--(0.65,-2.86);
\node[font=\scriptsize,anchor=west] at (0.75,-2.86) {$M_3$};
\draw[uncovered] (1.9,-2.86)--(2.55,-2.86);
\node[font=\scriptsize,anchor=west] at (2.65,-2.86) {uncovered};
\node[font=\scriptsize,below right=1pt] at (free2) {$\ell_1$};
\node[font=\scriptsize,below right=1pt] at (free9) {$\ell_2$};
\node[font=\scriptsize,above left=1pt] at (free20) {$r_1$};
\node[font=\scriptsize,above right=1pt] at (free30) {$r_2$};

\foreach \p in {
  n0four,n0three,n0two,n0seven,n0five,n0eight,n0six,n0nine,
  n1two,n1three,n1four,n1nine,n1six,n1eight,n1five,n1seven,
  n2four,n2three,n2two,n2seven,n2five,n2eight,n2six,n2nine,
  t4,t2,t24,t10,t5,t25,t7,t9} {\node[qv] at (\p) {};}
\foreach \p in {free2,free9,free20,free30} {\node[freeend] at (\p) {};}

\end{tikzpicture}
\space
\caption{Attaining $3$-PM-labellings of $N_4$ and $Q$. The vertices
outside the three copies of $N_4$ in $Q$ induce a seven-vertex tree and
an isolated vertex. Parallel lines indicate that an edge belongs
to two matchings.}
\label{fig:Q}
\end{figure}
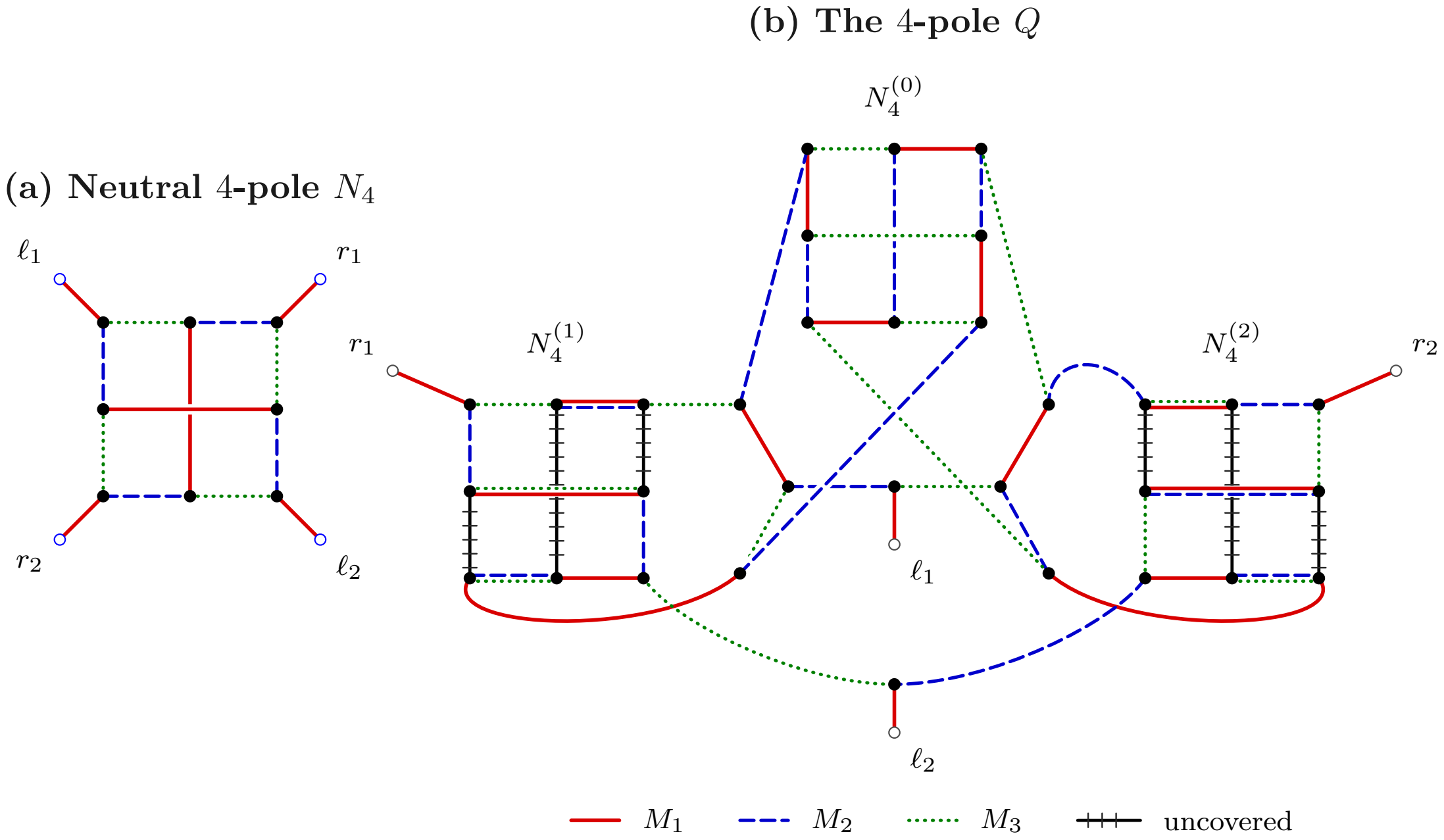

\paragraph{Construction.}
The $4$-pole $N_4$ in Figure~\ref{fig:Q} is obtained by deleting two
adjacent vertices of the Petersen graph.
In each panel the connectors are $(\ell_1,\ell_2)$ and $(r_1,r_2)$.
The $4$-pole $Q$ has $32$ vertices and hence $48$ assigned edges.

The \emph{excess} of an edge is the number of matchings that use it,
minus $1$ if the edge is covered, and $0$ if it is uncovered.
We verified the following by a direct computation and, independently, in Lean.

\begin{lemma}\label{lem:cc4cost}
In every $3$-PM-labelling of $Q$, the total excess of its assigned edges is
at least $6$. Moreover, $Q$ and $N_4$ have $3$-PM-labellings with boundary
labelling $(\{1\},\{1\})$ on both connectors and with $6$ and $0$
uncovered assigned edges, respectively.
\end{lemma}

The graphs obtained from $Q$ and $N_4$ by deleting their dangling edges, in that order, have graph6 records
{\footnotesize
\begin{verbatim}
_CGG??A?COG@??C?o?Oa?@?O??y????_D????@?OG?C???FGO???G_?_O????_?@?O??G?_??OC????????[
GgAQpW
\end{verbatim}
}
The end-vertices at $(\ell_1,\ell_2,r_1,r_2)$ have numbers
$(2,9,20,30)$ for $Q$ and $(2,3,0,4)$ for $N_4$, with numbering from $0$.
An exhaustive enumeration of triples of perfect matchings of $Q$, with
repetition, verifies both assertions about $Q$. Figure~\ref{fig:Q}
gives the required $3$-PM-labelling of $N_4$.

\begin{lemma}\label{lem:cc4sumdefect}
Let $W$ be a circular word over $\{Q,N_4\}$ with at least $2$ blocks,
of which $a$ are copies of $Q$. Then $\df(G(W))=6a$.
\end{lemma}

\begin{proof}
Given a $3$-PM-labelling of $G(W)$, cut each junction edge into two dangling
edges with the same label. This gives a $3$-PM-labelling of each block.
Recall from Section~\ref{sec:framework} that a block's assigned edges are its
edges and the dangling edges at its right connector. Edges keep their labels,
and each junction edge is counted once, with the label of its dangling edge in
the preceding block. Thus the total excess of $G(W)$ is the sum of the excesses
on the assigned edges of the blocks. By Lemma~\ref{lem:cc4cost} this sum is at
least $6a$. The three matchings together use $|E(G(W))|$ edges,
counting repetitions, so the total excess equals $|E(G(W))|$ minus the number of
covered edges, that is, the number of uncovered edges. Hence $\df(G(W))\ge6a$.

Conversely, the $3$-PM-labellings in Lemma~\ref{lem:cc4cost} agree at every
junction and leave $6$ assigned edges uncovered per copy of $Q$ and $0$ per copy
of $N_4$. Thus $\df(G(W))=6a$.
\end{proof}

It remains to check that $G(W)$ lies in the class: we show that it has
girth $5$ and cyclic connectivity $4$.

\begin{lemma}\label{lem:four-pole-boundary}
Let $R$ be a $4$-pole obtained from a cyclically $4$-connected
cubic graph $G$ by deleting vertices or cutting edges. If the four
end-vertices of $R$ are distinct, then
\[
 |\partial_R S|\ge4\qquad\text{for every }S\subseteq V(R)
 \text{ with }|S|\ge2.
\]
\end{lemma}

\begin{proof}
Fix $S\subseteq V(R)$ with $|S|\ge2$. If all four
end-vertices lie in $S$, the four dangling edges already give
$|\partial_R S|\ge4$. So we may choose an end-vertex $v$ outside $S$.

Suppose first that $v$ is the only vertex of $R$ outside $S$.
Exactly one dangling edge is incident with $v$, since the four
end-vertices are distinct. The other three dangling edges are incident
with vertices in $S$. Moreover, the two remaining edges at $v$ both
join $v$ to $S$. Thus $|\partial_R S|=3+2=5$.

Now suppose that at least two vertices of $R$ lie outside $S$.
In the original graph $G$, both $S$ and its complement then contain
at least two vertices. By Lemma~\ref{lem:cc4-singleton}, at least four
edges of $G$ join $S$ to its complement.

Each of these edges contributes one edge to $\partial_R S$.
Indeed, consider such an edge $xy$ with $x\in S$. If $xy$ survives in
$R$, it still joins $S$ to a vertex outside $S$. If we delete $y$ or
cut $xy$, the dangling edge left at $x$ belongs to $\partial_R S$.
Thus $|\partial_R S|\ge|\partial_G S|\ge4$.
\end{proof}

\begin{lemma}\label{lem:closure}
Let $W$ be a circular word over $\{Q,N_4\}$ with at least $2$ blocks. Then $G(W)$ is cubic, has girth at least $5$ and is cyclically $4$-connected.
\end{lemma}

\begin{proof}
We checked the following facts about $Q$ and $N_4$ by
inspecting Figure~\ref{fig:Q}. Each block is bridgeless, has girth
at least $5$ and has four distinct, pairwise nonadjacent end-vertices.
It contains two edge-disjoint paths between its connectors, using both
dangling edges at each connector. We also verified the girth bound,
the end-vertex conditions and the two paths by direct computation
and, independently, in Lean.

Lemma~\ref{lem:four-pole-boundary} applies to $N_4$ since it
is obtained by deleting two adjacent vertices of the Petersen graph.
To see that it also applies to $Q$, join the two dangling edges of
each connector to each other. We verified by computer that the
resulting cubic graph $G_{32}$ has cyclic connectivity $4$.

We now apply Lemma~\ref{lem:composition-cuts} with $m=2$,
$k=4$ and $t=1$. The word $W$ has at least two blocks, and the only
strips to check are single blocks $R$. Whenever $R[S]$ contains a
cycle, we have $|S|\ge2$, so Lemma~\ref{lem:four-pole-boundary}
gives $|\partial_R S|\ge4$. Hence $G(W)$ is cyclically
$4$-edge-connected.

The graph $G(W)$ is cubic, since its blocks are. A cycle inside a block
has length at least $5$. Any other cycle uses a junction edge, and it
must return across the circle of blocks, so it uses at least two
junction edges. Between two consecutive junction edges it runs inside
one block from one end-vertex to a different end-vertex, which takes
at least $2$ edges since the end-vertices are pairwise nonadjacent.
So such a cycle has length at least $3$ per junction edge, hence at
least $6$.
\end{proof}

\begin{theorem}\label{thm:cc4-interval}
Let $W$ be a circular word over $\{Q,N_4\}$ with at least $2$ blocks,
of which $a$ are copies of $Q$. Then $G(W)$ is cubic, has girth $5$ and cyclic
connectivity $4$, and satisfies $\df(G(W))=6a$.
Consequently every rational in $[7/8,1)$ equals $m_3(G)$ for
infinitely many such graphs.
\end{theorem}

\begin{proof}
Lemma~\ref{lem:closure} shows that $G(W)$ is cubic, has girth at least $5$
and is cyclically $4$-connected. Both $Q$ and $N_4$ contain a
pentagon, and the $4$ edges joining one block to the rest of $G(W)$
form a cycle-separating cut, since both sides contain a block. Hence
the girth is $5$ and the cyclic connectivity is $4$.
By Lemma~\ref{lem:cc4sumdefect}, $\df(G(W))=6a$.

Let $b$ be the number of copies of $N_4$ in $W$. The graph $G(W)$ has
$32a+8b$ vertices and hence $48a+12b$ edges, so
\[
 m_3(G(W))=1-\frac{\df(G(W))}{|E(G(W))|}=1-\frac{6a}{48a+12b}.
\]
This value does not change when $a$ and $b$ are multiplied by a common
positive integer, so for all integers $a\ge1$ and $b\ge0$ it is
attained by graphs of unbounded order. Lemma~\ref{lem:interpolation}
with $\delta=6$, $\alpha=48$ and $\beta=12$ completes the proof.
\end{proof}

\section{Cyclic connectivity 5}
\label{sec:cc5}

\begin{figure}[ht]
\centering
\begin{tikzpicture}[x=0.76cm,y=0.76cm,line cap=round,line join=round,
  scale=0.94,transform shape,
  cell/.style={rounded corners=5pt,fill=blue!4,draw=black!24,line width=0.45pt},
  vtx/.style={circle,fill=black,draw=black,inner sep=1.05pt,minimum size=2.1pt},
  freeend/.style={circle,draw=black!65,fill=white,inner sep=0.9pt},
  uncovered/.style={draw=black,line width=1pt,
    postaction={decorate,decoration={markings,
      mark=between positions 3pt and -3pt step 4pt with {
        \draw[black,line width=0.45pt] (0,-2pt)--(0,2pt);}}}},
  mone/.style={draw=red!85!black,line width=0.9pt},
  mtwo/.style={draw=blue!80!black,line width=0.9pt,dash pattern=on 4pt off 2pt},
  mthree/.style={draw=green!48!black,line width=0.9pt,dash pattern=on 0.25pt off 2pt},
  cell pass/.style={preaction={draw=blue!4,solid,line width=2.65pt}},
  gap/.style={draw=white,solid,line width=2.65pt},
  title/.style={font=\small\bfseries,inner sep=1pt},
  label/.style={font=\scriptsize,inner sep=1pt},
  celllabel/.style={font=\scriptsize,inner sep=1pt}
]

\node[title] at (4.7,4.35) {(a) $P$};
\node[title] at (14.8,4.35) {(b) $C$};

\filldraw[cell] (-2.05,-1.85) rectangle (2.05,2.15);
\filldraw[cell] (2.65,-1.85) rectangle (6.75,2.15);
\filldraw[cell] (7.35,-1.85) rectangle (11.45,2.15);
\node[celllabel] at (0,2.38) {$N_1$};
\node[celllabel] at (4.7,2.38) {$N_2$};
\node[celllabel] at (9.4,2.38) {$N_3$};

\coordinate (p3) at (1.176,1.618); \coordinate (p5) at (-1.176,1.618);
\coordinate (p18) at (-0.951,-0.309); \coordinate (p21) at (0,-1);
\coordinate (p17) at (0.951,-0.309); \coordinate (p6) at (0.588,0.809);
\coordinate (p22) at (-0.588,0.809);
\coordinate (p0) at (5.876,1.618); \coordinate (p7) at (3.524,1.618);
\coordinate (p11) at (3.749,-0.309); \coordinate (p16) at (4.7,-1);
\coordinate (p12) at (5.651,-0.309); \coordinate (p15) at (5.288,0.809);
\coordinate (p8) at (4.112,0.809);
\coordinate (p1) at (10.576,1.618); \coordinate (p14) at (8.224,1.618);
\coordinate (p20) at (8.449,-0.309); \coordinate (p26) at (9.4,-1);
\coordinate (p23) at (10.351,-0.309); \coordinate (p25) at (9.988,0.809);
\coordinate (p24) at (8.812,0.809);

\coordinate (p4) at (1.8,-2.65); \coordinate (p2) at (2.7,-2.65);
\coordinate (p10) at (3.6,-2.65); \coordinate (p9) at (4.5,-2.65);
\coordinate (p13) at (6.0,-2.65); \coordinate (p19) at (7.5,-2.65);

\draw[mone] (p1)--(p14) (p4)--(p11)
  (p6)--(p21) (p15)--(p16) (p20)--(p25) (p2)--(p10);
\draw[mtwo] (p0)--(p7) (p1)--(p25) (p4)--(p17)
  (p9)--(p10) (p11)--(p15) (p13)--(p19);
\draw[mthree] (p0)--(p15) (p2)--(p4) (p7)--(p8)
  (p9)--(p13) (p14)--(p24) (p19)--(p20) (p25)--(p26);

\draw[uncovered] (p3)--(p5) (p6)--(p18);
\draw[uncovered,cell pass] (p17)--(p22);
\draw[mthree,cell pass] (p21)--(p22);
\draw[mtwo,cell pass] (p8)--(p16) (p24)--(p26);
\draw[mtwo,cell pass] (p20)--(p23);
\draw[mthree,cell pass] (p11)--(p12);
\draw[mone,cell pass] (p8)--(p12) (p23)--(p24);

\draw[mone] ($(p5)!0.72pt!90:(p22)$)--($(p22)!0.72pt!-90:(p5)$);
\draw[mtwo] ($(p5)!0.72pt!-90:(p22)$)--($(p22)!0.72pt!90:(p5)$);
\draw[mtwo] ($(p3)!0.72pt!90:(p6)$)--($(p6)!0.72pt!-90:(p3)$);
\draw[mthree] ($(p3)!0.72pt!-90:(p6)$)--($(p6)!0.72pt!90:(p3)$);
\draw[blue!4,line width=4pt] (p17)--(p18);
\draw[mone] ($(p17)!0.72pt!90:(p18)$)--($(p18)!0.72pt!-90:(p17)$);
\draw[mthree] ($(p17)!0.72pt!-90:(p18)$)--($(p18)!0.72pt!90:(p17)$);

\draw[mone] (p7)--(p3);
\draw[mthree] (p1) .. controls (11.8,3.9) and (-2.4,3.9) .. (p5);

\draw[gap] ($(p21)!0.52!(p2)$)--($(p21)!0.85!(p2)$);
\draw[mtwo] (p21)--(p2);
\draw[mone] (p0)--(p19);
\draw[gap] (p12) .. controls (6.25,-0.75) and (7.6,0.55) .. (p14);
\draw[mtwo] (p12) .. controls (6.25,-0.75) and (7.6,0.55) .. (p14);
\draw[gap] ($(p13)!0.30!(p26)$)--($(p13)!0.63!(p26)$);
\draw[mone] (p13)--(p26);

\coordinate (pellone) at (4.12,-3.42); \coordinate (prtwo) at (3.08,-3.42);
\coordinate (pelltwo) at (11.25,-0.45); \coordinate (prone) at (-1.82,-0.45);
\coordinate (psingle) at (4.7,-1.62);
\draw[mone] (p9)--(pellone);
\draw[mthree] (p23)--(pelltwo) (p10)--(prtwo) (p16)--(psingle);
\draw[mtwo] (p18)--(prone);

\foreach \v in {p0,p1,p2,p3,p4,p5,p6,p7,p8,p9,p10,p11,p12,p13,p14,
  p15,p16,p17,p18,p19,p20,p21,p22,p23,p24,p25,p26} {
  \node[vtx] at (\v) {};
}
\foreach \v in {pellone,prtwo,pelltwo,prone,psingle} {\node[freeend] at (\v) {};}
\node[label,below=1pt] at (pellone) {$\ell_1$};
\node[label,above right=1pt] at (pelltwo) {$\ell_2$};
\node[label,above left=1pt] at (prone) {$r_1$};
\node[label,below left=1pt] at (prtwo) {$r_2$};
\node[label,left=1pt] at (psingle) {$s$};

\begin{scope}[shift={(14.8,0.55)}]
  \coordinate (c0) at (-1.05,0.72); \coordinate (c1) at (-1.05,-0.72);
  \coordinate (c2) at (0.45,-1.13); \coordinate (c3) at (1.35,0);
  \coordinate (c4) at (0.45,1.13);
  \coordinate (cellone) at (-1.75,0.72); \coordinate (celltwo) at (-1.75,-0.72);
  \coordinate (crone) at (1.75,-1.13); \coordinate (crtwo) at (1.75,1.13);
  \coordinate (csingle) at (1.35,-0.64);
  \draw[mone] (c1)--(c2) (c3)--(c4) (c0)--(cellone);
  \draw[mtwo] (c0)--(c4) (c1)--(celltwo) (c2)--(crone) (c3)--(csingle);
  \draw[mthree] (c0)--(c1) (c2)--(c3) (c4)--(crtwo);
  \foreach \v in {c0,c1,c2,c3,c4} {\node[vtx] at (\v) {};}
  \foreach \v in {cellone,celltwo,crone,crtwo,csingle} {\node[freeend] at (\v) {};}
  \node[label,left=1pt] at (cellone) {$\ell_1$};
  \node[label,left=1pt] at (celltwo) {$\ell_2$};
  \node[label,right=1pt] at (crone) {$r_1$};
  \node[label,right=1pt] at (crtwo) {$r_2$};
  \node[label,right=1pt] at (csingle) {$s$};
\end{scope}

\draw[mone] (0,-4.65)--(0.55,-4.65);
\node[label,anchor=west] at (0.65,-4.65) {$M_1$};
\draw[mtwo] (1.6,-4.65)--(2.15,-4.65);
\node[label,anchor=west] at (2.25,-4.65) {$M_2$};
\draw[mthree] (3.2,-4.65)--(3.75,-4.65);
\node[label,anchor=west] at (3.85,-4.65) {$M_3$};
\draw[uncovered] (4.8,-4.65)--(5.45,-4.65);
\node[label,anchor=west] at (5.55,-4.65) {uncovered};
\end{tikzpicture}
\space
\caption{$3$-PM-labellings of $P$ and $C$ with $3$ and $0$ uncovered edges.}
\label{fig:cc5-pc}
\end{figure}
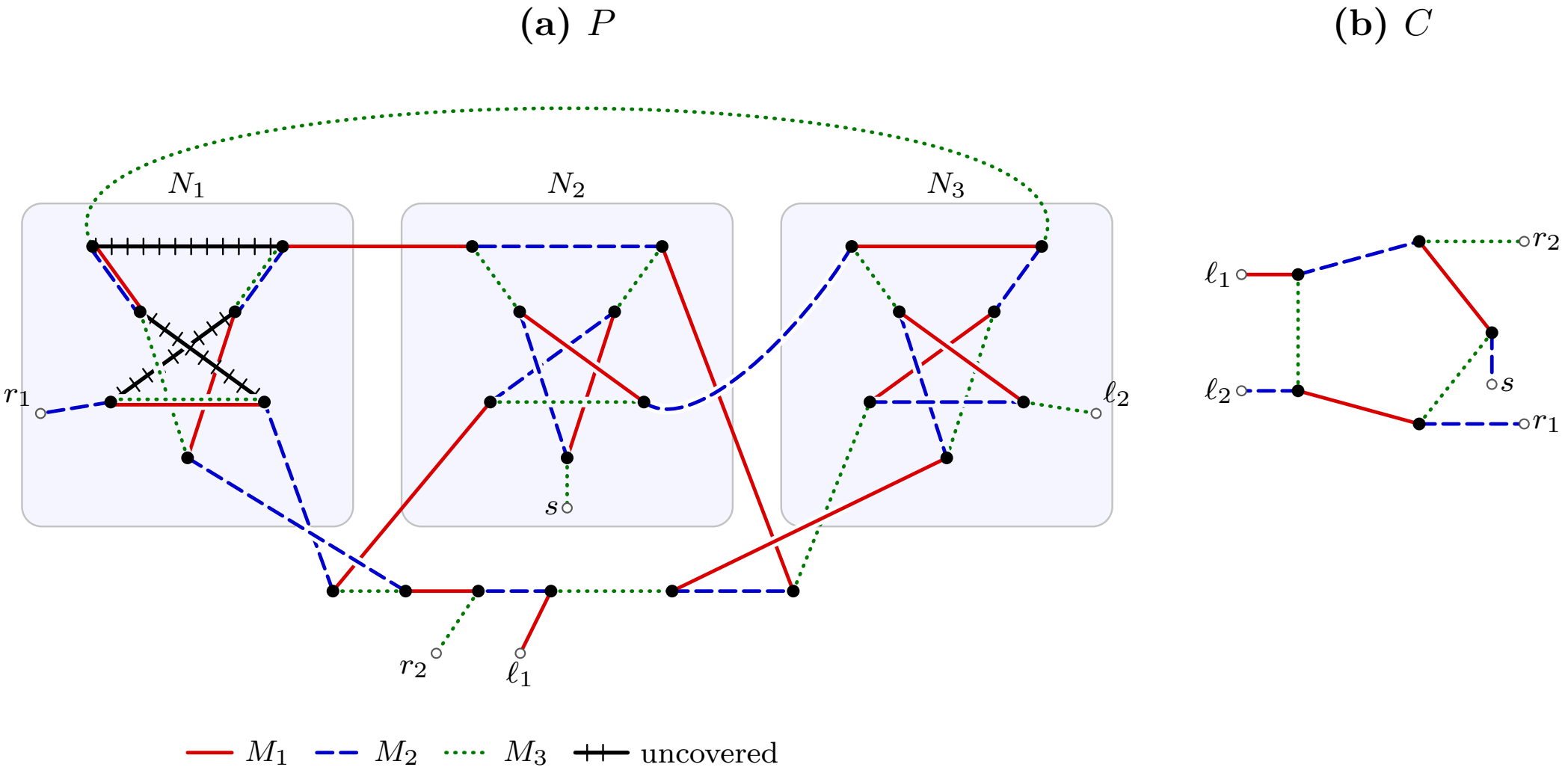

\paragraph{Construction.}
Figure~\ref{fig:cc5-pc} shows the $5$-poles $P$ and $C$. The $27$-vertex
$5$-pole $P$ consists of three Petersen negators joined in a triangle
and attached to a path on $6$ vertices. A Petersen negator is obtained
by deleting a $3$-vertex path from the Petersen graph. The $5$-pole $C$
is a pentagon with a dangling edge at each vertex. Each of $P$ and $C$
has an ordered left connector $(\ell_1,\ell_2)$, an ordered right
connector $(r_1,r_2)$ and one further dangling edge $s$.

\begin{figure}[ht]
\centering
\begin{tikzpicture}[
  x=1.18cm,y=0.90cm,
  pole/.style={circle,draw,fill=white,inner sep=1.8pt},
  pair/.style={semithick},
  antipodal/.style={blue!65!black,dashed}
]
  \foreach \i [evaluate=\i as \angle using {30+60*\i}] in {0,...,5} {
    \coordinate (p\i) at (\angle:2);
  }
  \draw[antipodal] (p0) to[bend left=13] (p3);
  \draw[antipodal] (p1) to[bend left=13] (p4);
  \draw[antipodal] (p2) to[bend right=13] (p5);
  \foreach \i [evaluate=\i as \next using {int(mod(\i+1,6))}] in {0,...,5} {
    \draw[pair] (p\i) to[bend left=8] (p\next);
    \draw[pair] (p\i) to[bend right=8] (p\next);
  }
  \foreach \i in {0,...,5} {
    \node[pole] at (p\i) {$T_\i$};
  }

  \begin{scope}[xshift=5.25cm,x=1cm,y=1cm]
    \draw[pair] (-1.05,0.22)--(1.05,0.22)
                (-1.05,-0.22)--(1.05,-0.22);
    \draw[antipodal] (0,0)--(0,-1.03);
    \node[draw,rounded corners=2pt,fill=white,
          minimum width=1.05cm,minimum height=0.96cm] at (0,0) {$T_i$};
    \node[font=\scriptsize,align=right,anchor=east] at (-1.10,0)
      {from $T_{i-1}$};
    \node[font=\scriptsize,align=left,anchor=west] at (1.10,0)
      {to $T_{i+1}$};
    \node[font=\scriptsize,anchor=north] at (0,-1.07)
      {to $T_{i+m/2}$};
  \end{scope}
\end{tikzpicture}
\space
\caption{The arrangement of the copies for $m=6$ and the junctions at $T_i$.}
\label{fig:doubled-cycle}
\end{figure}
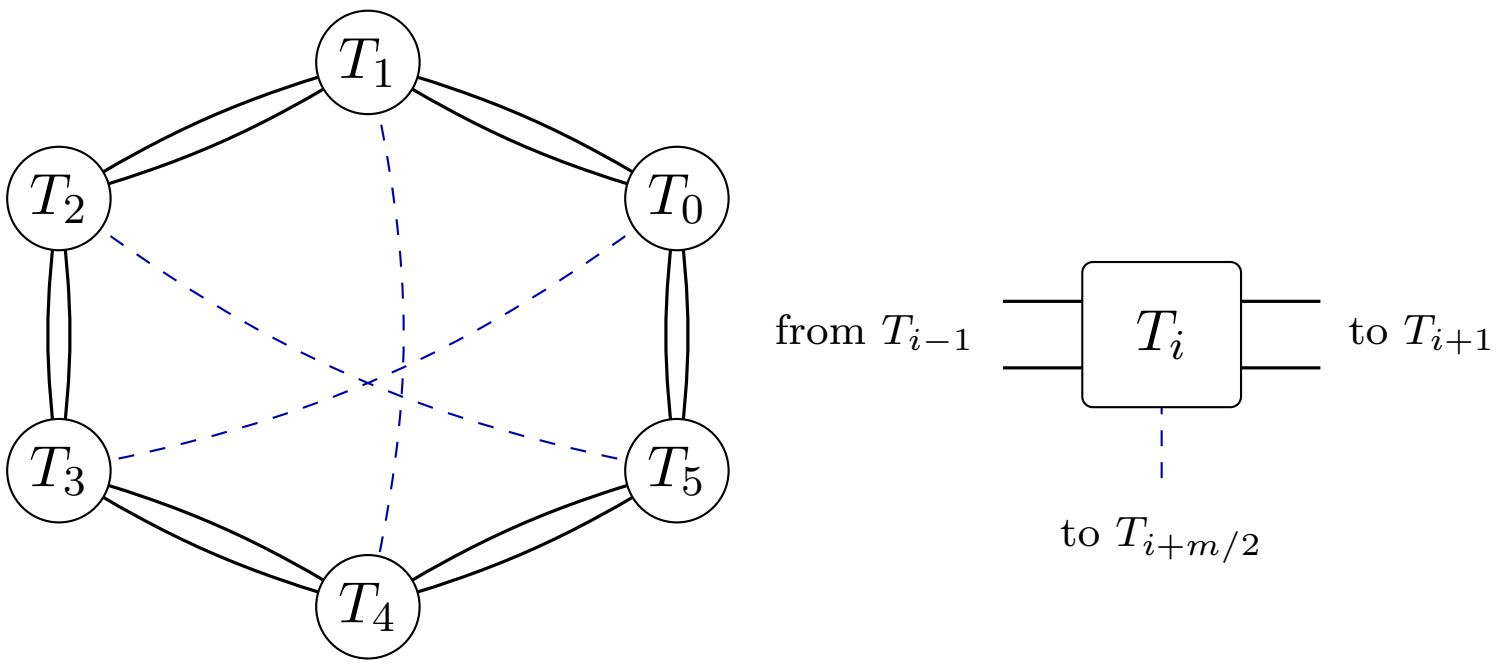

Let $W=T_0T_1\cdots T_{m-1}$ be a circular word over $\{P,C\}$ of even
length $m\ge6$. Take a copy of each letter, again denoted by $T_i$, and
join the right connector of $T_i$ to the left connector of $T_{i+1}$,
with indices modulo $m$. Join the dangling edges $s$ of each
antipodal pair $T_i,T_{i+m/2}$ into an edge, which we call a
\emph{diagonal} (Figure~\ref{fig:doubled-cycle}). The resulting
graph $D(W)$ is cubic, because the end-vertices of each copy are
distinct.

For a $3$-PM-labelling $\varphi$ of a copy $X$ of $P$ or $C$, let
$d(X,\varphi)$ count each uncovered edge twice and each uncovered
dangling edge once. The \emph{type} of the left or right connector
under $\varphi$ is the pair of sizes of its two labels, in connector
order.

We verified the following by a direct computation and, independently, in Lean.

\begin{lemma}\label{lem:cc5potential}
For every $3$-PM-labelling $\varphi$ of $P$ we have $d(P,\varphi)\ge5$.
If $d(P,\varphi)=5$, the left connector has type $(0,2)$ or the right
connector has type $(2,0)$. If the left connector has type $(2,0)$ or
the right connector has type $(0,2)$, then $d(P,\varphi)\ge8$.
\end{lemma}

The graph obtained from $P$ by deleting its dangling edges has graph6 record
\begin{verbatim}
Z?HOc_@?@?`??H?CG?S?G?GCG??C?K?A???@G_??G?G_??C??G@O??G??G?W
\end{verbatim}
The end-vertices at $(\ell_1,\ell_2,r_1,r_2,s)$ have numbers
$(9,23,18,10,16)$, with numbering from $0$.

\begin{lemma}\label{lem:cc5defect}
Let $W$ be a circular word over $\{P,C\}$ of even length at least $6$
with $a$ copies of $P$. Then $\df(D(W))\ge3a$. If $W=w^{12}$ for some
word $w$, then $\df(D(W))=3a$.
\end{lemma}

\begin{proof}
A $3$-PM-labelling $\varphi$ of $D(W)$ gives a $3$-PM-labelling $\varphi_i$ of each
copy $T_i$. Summing $d(T_i,\varphi_i)$ counts every uncovered edge
twice, since an edge is counted twice within its copy and every other
edge once at each end. We show that the sum is at least $6a$. Take $6$
as the target for a copy of $P$ and $0$ for a copy of $C$.

The two connectors joined at the junction between $T_i$ and $T_{i+1}$
have the same type. Call the junction \emph{unbalanced} if this type
is $(0,2)$ or $(2,0)$. For type $(0,2)$, the copy $T_{i+1}$ is its
\emph{short} side and $T_i$ is its \emph{long} side. For type $(2,0)$
the roles are exchanged. By Lemma~\ref{lem:cc5potential}, a copy of $P$
meets its target unless it is the short side of some junction, and
then it is at most $1$ short. If it is the long side of some junction,
it has at least $2$ extra. A copy
of $C$ has an uncovered dangling edge at each junction of which it is
the long side. Each copy lies at only $2$ of these junctions. Thus
for every copy, $d(T_i,\varphi_i)$ is at least the target, plus the
number of junctions of which $T_i$ is the long side, minus the number
of junctions of which it is the short side. Every unbalanced junction
has one long and one short side, so these corrections cancel in the
sum. Hence the sum is at least $6a$ and $\df(D(W))\ge3a$.

For equality, let $W=w^{12}$ and use the $3$-PM-labellings in
Figure~\ref{fig:cc5-pc}. In both of them, each connector carries two
distinct singleton labels. Appending the missing index gives an
ordering of the three matching indices. By renaming the matchings we
can prescribe this ordering at the left connector of a copy. The
ordering at its right connector then arises by a permutation of the
three positions that depends only on whether the copy is $P$ or $C$.
Label $T_0$ as in the figure and then $T_1,T_2,\ldots$ in turn, each
compatibly with its predecessor. Passing through one copy of $w$
permutes the positions by a fixed permutation $\pi$, and $\pi^6$ is
the identity. Hence $T_i$ and $T_{i+6|w|}=T_{i+m/2}$ receive the same
$3$-PM-labelling. The labels therefore agree at the junction closing the
cycle and on every diagonal. Each copy of $P$ has $3$ uncovered edges,
and all other edges of $D(W)$ are covered.
\end{proof}

It remains to check that $D(W)$ lies in the class: we show that it has girth $5$ and cyclic connectivity $5$.

We verified the following for words of length $6$ and $8$ by a direct computation; the whole lemma is also proved in Lean.

\begin{lemma}\label{lem:cc5cyclic}
For every circular word $W$ over $\{P,C\}$ of even length at least $6$,
the graph $D(W)$ has girth $5$ and cyclic connectivity $5$.
\end{lemma}

\begin{proof}
As in the proof of Lemma~\ref{lem:composition-cuts}, a copy $T_i$ is
\emph{split} by a cut $K$ if it has vertices on both sides, and
\emph{intact} otherwise. The graphs obtained from $P$ and $C$ by
deleting their dangling edges are connected and bridgeless, so each
split copy contributes at least $2$ of its edges to $K$.

We first show that if $m\ge10$ and $D(W)$ has a cycle-separating cut
$K$ with $|K|\le4$, then so does $D(W')$ for some word $W'$ of length
$m-2$. At most $2$ copies are split. Protect the split copies and,
for each side of $K$ that contains an intact copy, one such copy.
At most $4$ copies are protected, and there are $m/2\ge5$ antipodal
pairs, so both copies of some antipodal pair are unprotected. They are
intact; rotate the indices so that the pair is $T_0,T_{m/2}$. For
$j\in\{0,m/2\}$, delete $T_j$ and join the right connector of $T_{j-1}$
to the left connector of $T_{j+1}$. The copies $T_i$ and $T_{i+m/2}$
with $1\le i<m/2$ are now $m/2-1$ positions apart, so the diagonals
again join antipodal pairs and the new graph is $D(W')$ for the word
$W'$ obtained from $W$ by deleting the letters $T_0$ and $T_{m/2}$.

Let $K'$ be the cut of $D(W')$ whose sides are the sides of $K$
restricted to the remaining vertices. Each new edge replaces two
junction edges at the deleted copy $T_j$, one on its left and one on
its right. If the new edge belongs to $K'$, its ends lie on opposite
sides. Since $T_j$ is intact, exactly one of the two replaced edges
belongs to $K$. Distinct new edges replace distinct edges, and every
other edge of $K'$ belongs to $K$, so $|K'|\le|K|$. The cut $K'$ is
cycle-separating. Indeed, a side of $K$ that contains an intact copy
still contains the protected one, which contains a pentagon. A side
without intact copies lies within the split copies, so none of its
vertices is deleted and it still contains a cycle.

Applying this reduction inductively, starting from the words of
length $6$ and $8$, shows that $D(W)$ is cyclically $5$-connected
for every even length. Each copy contains a pentagon, and the
$5$ edges leaving a copy form a cycle-separating cut, so the cyclic
connectivity is exactly $5$. Since $m\ge6$, a cycle of length at most
$4$ would be separated from a copy with which it shares no vertex
by at most $4$ edges. Hence the girth is $5$.
\end{proof}

\begin{theorem}\label{thm:cc5interval}
Let $w$ be a nonempty word with $a$ copies of $P$ and $b$ copies of
$C$. Then $G=D(w^{12})$ has girth $5$ and cyclic connectivity $5$, and
\[
 m_3(G)=1-\frac{2a}{27a+5b}.
\]
Consequently every rational in $[25/27,1)$ equals $m_3(G)$ for
infinitely many such graphs.
\end{theorem}

\begin{proof}
Lemma~\ref{lem:cc5cyclic} gives the girth and cyclic connectivity, and
Lemma~\ref{lem:cc5defect} gives $\df(G)=36a$, since $w^{12}$ has $12a$ copies of $P$. The graph $G$ has
$12(27a+5b)$ vertices and hence $18(27a+5b)$ edges, which gives the
formula for $m_3(G)$. Its value does not change when $a$ and $b$ are
multiplied by a common positive integer, so it is attained by graphs
of unbounded order. Lemma~\ref{lem:interpolation} with $\delta=2$,
$\alpha=27$ and $\beta=5$ completes the proof.
\end{proof}

\section{Cyclic connectivity 6}
\label{sec:cc6}

\paragraph{Construction.}
We will again use a circular arrangement of building blocks. The blocks are constructed by superposition which replaces a cycle of a cubic graph by copies of the same multipole. Both the method
and the building blocks have appeared previously
(see e.g.~\cite{kochol1996,lukotkaoddness}).

\begin{figure}[ht]
\centering
\begin{tikzpicture}[x=0.95cm,y=0.95cm,line cap=round,line join=round,
  vtx/.style={circle,fill=black,inner sep=1.35pt},
  cycvtx/.style={circle,fill=white,draw=black,line width=0.8pt,inner sep=1.5pt},
  delvtx/.style={circle,draw=black,fill=white,dashed,line width=0.8pt,inner sep=1.4pt},
  deledge/.style={black!60,densely dashed,line width=0.65pt},
  wire/.style={black!75,line width=0.65pt},
  cyclee/.style={black,line cap=butt,line width=1.8pt,dash pattern=on 3pt off 2.5pt},
  pathe/.style={black,line width=1.8pt,dash pattern=on 3pt off 1.4pt},
  junc/.style={black,line width=1.1pt,-{Latex[length=4pt,width=3pt]}},
  lab/.style={font=\scriptsize,inner sep=1pt},
  connlab/.style={font=\scriptsize,inner sep=1pt},
  subtit/.style={font=\small\bfseries,inner sep=2pt}
]
\begin{scope}[shift={(0,0)}]
  \node[subtit] at (0,3.9) {$6$-pole $A=J_5-\{1,10\}$};

  \coordinate (in0) at (90:0.95);
  \coordinate (in1) at (162:0.95);
  \coordinate (in2) at (234:0.95);
  \coordinate (in3) at (306:0.95);
  \coordinate (in4) at (18:0.95);

  \coordinate (hub0) at (90:1.95);
  \coordinate (hub1) at (162:1.95);
  \coordinate (hub2) at (234:1.95);
  \coordinate (hub3) at (306:1.95);
  \coordinate (hub4) at (18:1.95);

  \coordinate (outa0) at (76:3.05);
  \coordinate (outa1) at (148:3.05);
  \coordinate (outa2) at (220:3.05);
  \coordinate (outa3) at (292:3.05);
  \coordinate (outa4) at (4:3.05);

  \coordinate (outb0) at (104:3.05);
  \coordinate (outb1) at (176:3.05);
  \coordinate (outb2) at (248:3.05);
  \coordinate (outb3) at (320:3.05);
  \coordinate (outb4) at (32:3.05);

  \coordinate (v10) at (in0);  \coordinate (v11) at (in1);  \coordinate (v12) at (in2);
  \coordinate (v13) at (in3);  \coordinate (v14) at (in4);

  \coordinate (v15) at (hub0); \coordinate (v16) at (hub1); \coordinate (v17) at (hub2);
  \coordinate (v18) at (hub3); \coordinate (v19) at (hub4);

  \coordinate (v0)  at (outa0); \coordinate (v1)  at (outa1); \coordinate (v2)  at (outa2);
  \coordinate (v3)  at (outa3); \coordinate (v4)  at (outa4);

  \coordinate (v5)  at (outb0); \coordinate (v6)  at (outb1); \coordinate (v7)  at (outb2);
  \coordinate (v8)  at (outb3); \coordinate (v9)  at (outb4);

  \draw[deledge] (v10) -- (v11);
  \draw[wire] (v11) -- (v12) -- (v13) -- (v14);
  \draw[deledge] (v14) -- (v10);

  \draw[deledge] (v10) -- (v15);
  \draw[wire] (v11) -- (v16);
  \draw[wire] (v12) -- (v17);
  \draw[wire] (v13) -- (v18);
  \draw[wire] (v14) -- (v19);

  \draw[wire] (v15) -- (v0);
  \draw[wire] (v15) -- (v5);

  \draw[deledge] (v16) -- (v1);
  \draw[wire] (v16) -- (v6);

  \draw[wire] (v17) -- (v2);
  \draw[wire] (v17) -- (v7);

  \draw[cyclee] (v3) -- (v18) -- (v8);
  \draw[cyclee] (v4) -- (v19) -- (v9);

  \draw[deledge] (v0) -- (v1);
  \draw[deledge] (v1) -- (v2);
  \draw[wire] (v2) to[bend right=10] (v3);
  \draw[cyclee] (v3) to[bend right=14] (v4);
  \draw[wire] (v4) to[bend right=18] (v5);
  \draw[wire] (v5) to[bend right=10] (v6);
  \draw[wire] (v6) to[bend right=10] (v7);
  \draw[wire] (v7) to[bend right=10] (v8);
  \draw[cyclee] (v8) to[bend right=12] (v9);
  \draw[wire] (v9) to[bend right=18] (v0);

  \foreach \i in {0,2,5,6,7,11,12,13,14,15,16,17} {
    \node[vtx] at (v\i) {};
  }
  \foreach \i in {3,4,8,9,18,19} {
    \node[cycvtx] at (v\i) {};
  }
  \node[delvtx] at (v1) {};
  \node[delvtx] at (v10) {};

  \node[font=\scriptsize\bfseries,text=black,above left=1pt of v1] {$1$};
  \node[font=\scriptsize\bfseries,text=black,below=2pt of v10] {$10$};

  \node[lab,below left=3pt of v11] {$11$};
  \node[lab,right=3pt of v14] {$14$};
  \node[lab,above=5pt of v15] {$15$};
  \node[connlab,above left=0pt] at ($(v10)!0.5!(v11)$) {$\ell_1$};
  \node[connlab,above right=0pt] at ($(v10)!0.5!(v14)$) {$\ell_2$};
  \node[connlab,right=2pt] at ($(v10)!0.5!(v15)$) {$\ell_3$};

  \node[lab,above right=0pt of v0] {$0$};
  \node[lab,below left=0pt of v2] {$2$};
  \node[lab,left=2pt of v16] {$16$};
  \node[connlab,above] at ($(v1)!0.5!(v0)$) {$r_1$};
  \node[connlab,left] at ($(v1)!0.5!(v2)$) {$r_2$};
  \node[connlab,above right=4pt] at ($(v1)!0.65!(v16)$) {$r_3$};

  \node[lab,below right=0pt of v3] {$3$};
  \node[lab,right=2pt of v4] {$4$};
  \node[lab,above=2pt of v5] {$5$};
  \node[lab,left=2pt of v6] {$6$};
  \node[lab,below left=0pt of v7] {$7$};
  \node[lab,below=2pt of v8] {$8$};
  \node[lab,below right=1pt of v9] {$9$};
  \node[lab,below=2pt of v12] {$12$};
  \node[lab,below=2pt of v13] {$13$};
  \node[lab,below left=4pt of v17] {$17$};
  \node[lab,below left=3pt of v18] {$18$};
  \node[lab,below=6pt of v19] {$19$};

  \node[font=\scriptsize] at (0,-3.45) {Hexagon $3,4,19,9,8,18$};
\end{scope}

\end{tikzpicture}
\space
\caption{The $6$-pole $A$ with the hexagon $3,4,19,9,8,18$ (heavy dashed).
Thin dashed edges and dashed circles mark the edges and vertices deleted from $J_5$.}
\label{fig:cc6-pieces}
\end{figure}
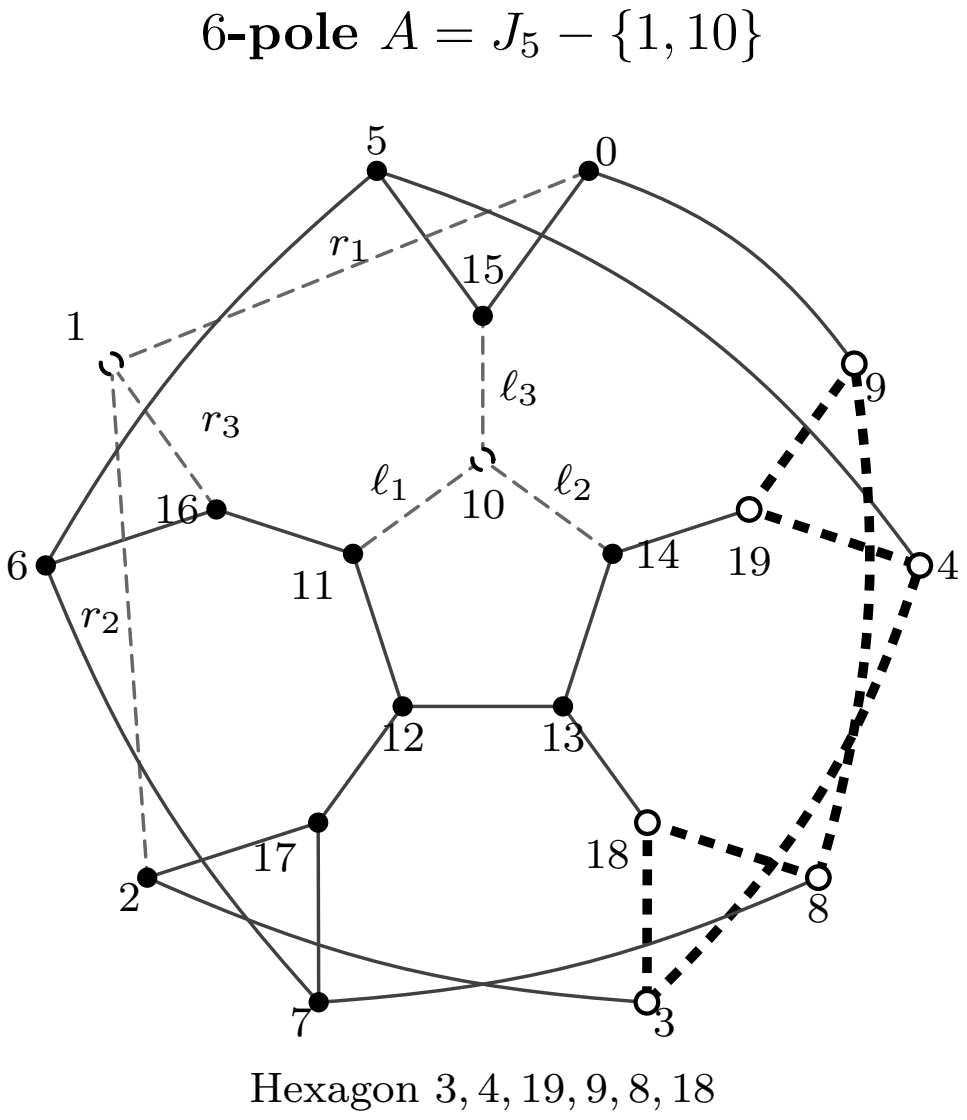

The $6$-pole $A$ (our superedge) is obtained from the flower snark $J_5$~\cite{isaacs}, which has $20$ vertices, by deleting two non-adjacent vertices $1$ and $10$ (Figure~\ref{fig:cc6-pieces}). The three edges at $10$ become the left dangling edges $\ell_1,\ell_2,\ell_3$ of $A$, and the three edges at $1$ become the right dangling edges $r_1,r_2,r_3$. So $A$ has $18$ vertices and $24$ non-dangling edges.

\begin{figure}[ht]
\centering
\begin{tikzpicture}[x=0.8cm,y=0.85cm,line cap=round,line join=round,
  mpole/.style={draw=black!75,fill=gray!8,rounded corners=3pt,line width=0.85pt},
  vtx/.style={circle,fill=black,inner sep=1.6pt},
  wire/.style={black!85,line width=0.9pt},
  lab/.style={font=\scriptsize,inner sep=1pt},
  ord/.style={font=\small\bfseries,inner sep=1pt},
  cname/.style={font=\small,inner sep=1pt},
  note/.style={font=\scriptsize,text=black!70,inner sep=1pt}
]

\node[mpole,minimum width=2.0cm,minimum height=1.6cm,font=\small\bfseries,text=black!85] (A0) at (0.5,0) {$A_0$};
\node[mpole,minimum width=2.0cm,minimum height=1.6cm,font=\small\bfseries,text=black!85] (A1) at (5.5,0) {$A_1$};
\node[mpole,minimum width=2.0cm,minimum height=1.6cm,font=\small\bfseries,text=black!85] (Ak) at (10.5,0) {$A_{k-1}$};

\draw[wire] (-0.5,0.5) -- node[pos=0.5,above,lab] {$\ell_1$} (-3.2,0.5);
\draw[wire] (-0.5,0.0) -- node[pos=0.5,above,lab] {$\ell_2$} (-3.2,0.0);
\draw[wire] (-1.6,-1.0) -- (-3.2,-1.0);
\node[ord,anchor=east] at (-3.3,0.5) {1};
\node[ord,anchor=east] at (-3.3,0.0) {2};
\node[ord,anchor=east] at (-3.3,-1.0) {3};
\node[cname] at (-1.9,1.35) {left connector};

\node[vtx] (u0) at (-1.6,-1.0) {};
\draw[wire] (u0) -- node[pos=0.55,below,lab] {$\ell_3$} (-0.5,-0.5);
\draw[wire] (u0) -- (-1.6,-1.8);
\node[font=\small,inner sep=1pt,anchor=north east] at (-1.7,-1.1) {$u_0$};

\draw[wire] (1.5,0.5) -- node[pos=0.2,above,lab] {$r_1$} node[pos=0.8,above,lab] {$\ell_1$} (4.5,0.5);
\draw[wire] (1.5,0.0) -- node[pos=0.2,above,lab] {$r_2$} node[pos=0.8,above,lab] {$\ell_2$} (4.5,0.0);
\draw[wire] (1.5,-0.5) -- node[pos=0.5,below,lab] {$r_3$} (3.0,-1.0);
\draw[wire] (3.0,-1.0) -- node[pos=0.5,below,lab] {$\ell_3$} (4.5,-0.5);
\node[vtx] (u1) at (3.0,-1.0) {};
\node[font=\small,inner sep=1pt,anchor=west] at (3.1,-1.1) {$u_1$};
\draw[wire] (u1) -- (3.0,-1.8);

\node[font=\large,fill=white,inner sep=2pt] at (8.0,0.0) {$\cdots$};
\node[note] at (8.0,-1.35) {copies $A_2,\dots,A_{k-2}$ and their cycle vertices omitted};

\draw[wire] (11.5,0.5) -- node[pos=0.5,above,lab] {$r_1$} (13.7,0.5);
\draw[wire] (11.5,0.0) -- node[pos=0.5,above,lab] {$r_2$} (13.7,0.0);
\draw[wire] (11.5,-0.5) -- node[pos=0.5,above,lab] {$r_3$} (13.7,-0.5);
\node[ord,anchor=west] at (13.8,0.5) {1};
\node[ord,anchor=west] at (13.8,0.0) {2};
\node[ord,anchor=west] at (13.8,-0.5) {3};
\node[cname] at (12.6,1.35) {right connector};

\end{tikzpicture}
\space
\caption{A block obtained by cutting the right connector of $A_{k-1}$.}
\label{fig:cc6-replacement}
\end{figure}
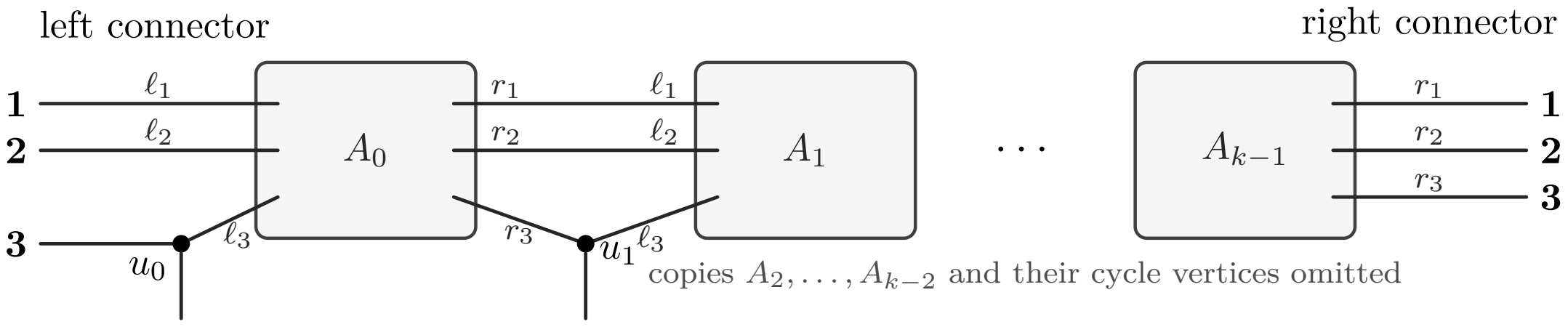

Superposition along a cycle $C=u_0u_1\cdots u_{k-1}u_0$ of a cubic graph $B$ replaces each edge $u_iu_{i+1}$ of $C$ by a copy $A_i$ of $A$, and keeps all other vertices and edges of $B$; indices are modulo $k$. Each cycle vertex $u_i$ receives a dangling edge for each of its two cycle edges. The dangling edge on the side of $A_{i-1}$ is joined to $r_3(A_{i-1})$, and the one on the side of $A_i$ to $\ell_3(A_i)$. Also $r_1(A_{i-1})$ is joined to $\ell_1(A_i)$ and $r_2(A_{i-1})$ to $\ell_2(A_i)$, see Figure~\ref{fig:cc6-replacement}. To obtain the block in Figure~\ref{fig:cc6-replacement}, we open the circular superposition at the right connector of $A_{k-1}$. This cuts the two junctions from $A_{k-1}$ to $A_0$ and the third junction from $A_{k-1}$ to $u_0$. The three exposed dangling edges form the right connector of the block.

The two blocks come from two base graphs. $P_6$ is obtained from the Petersen graph by superposition along the $6$-cycle that remains after deleting a vertex and its three neighbours. $N_6$ is obtained analogously from $K_4$, by superposition along a triangle of $K_4$. All vertices of the base graph are kept, so $P_6$ has $10+6\cdot 18=118$ vertices and $N_6$ has $4+3\cdot 18=58$ vertices. Thanks to the symmetries of the Petersen graph and $K_4$, the resulting $P_6$ and $N_6$ do not depend on which cycles we replace or where we make the final cut in the superposed graph.

A circular word $W$ over $\{P_6,N_6\}$ gives the graph $G(W)$ of Section~\ref{sec:framework}, where the $j$th right dangling edge is joined to the $j$th left one.

In a $3$-PM-labelling of a block, call a connector
\emph{lopsided} if its three labels are singletons and at least two
agree. In a $3$-edge-colouring the two connectors have the
same colour parities by the parity lemma, since each block has even
order. Thus the two connectors are either both lopsided or neither
is. The lower bound below tracks only whether each connector is lopsided.
Compared with the optimum, a lopsided left connector costs a block one
more uncovered edge, and a lopsided right connector can save one.
More precisely, we proved the following by a direct SAT solver computation and in Lean.

\begin{lemma}\label{lem:cc6blocks}
In any $3$-PM-labelling of $P_6$, the number of uncovered assigned edges is
at least $2$ when only the right connector is lopsided, at least $4$
when only the left is lopsided, and at least $3$ when both or neither
are lopsided. In any $3$-PM-labelling of $N_6$ with only the left connector
lopsided, at least $1$ assigned edge is uncovered.

Let $\sigma_0=(\{3\},\{2\},\{3\})$. There is a $3$-PM-labelling of $P_6$
with $3$ uncovered assigned edges and a $3$-PM-labelling of $N_6$ with $0$.
Both $3$-PM-labellings have boundary labelling $\sigma_0$ on both connectors.
\end{lemma}

\begin{lemma}\label{lem:sumdefect}
Let $W$ be a nonempty circular word over $\{P_6,N_6\}$ with $a$
copies of $P_6$. Then $\df(G(W))=3a$.
\end{lemma}

\begin{proof}
Cut each junction edge of a $3$-PM-labelled $G(W)$ into two dangling edges
with the same label. This gives a $3$-PM-labelling of each block. By the
rule for assigned edges in Section~\ref{sec:framework}, each
uncovered edge of $G(W)$ is counted once when we add the numbers
of uncovered assigned edges. Take $3$ as the target for a copy of
$P_6$ and $0$ for a copy of $N_6$.

By Lemma~\ref{lem:cc6blocks}, a block has fewer uncovered assigned edges
than its target only if it is a copy of $P_6$ whose right connector is
lopsided and whose left is not, and then it has one fewer. Follow $W$
to the right from such a block. The next blocks have both connectors
lopsided, and they meet their targets, until we reach a block whose
left connector is lopsided and whose right is not; this happens before
we return, since the starting block has a non-lopsided left connector.
That block has one more uncovered assigned edge than its target, and
it is reached in this way from only one block. Hence the surplus
compensates every deficit, and at least $3a$ edges are uncovered.

Conversely, take the $3$-PM-labellings from Lemma~\ref{lem:cc6blocks} with
$\sigma_0$ on both connectors. They agree at each junction and give
a $3$-PM-labelling of $G(W)$ with exactly $3a$ uncovered edges.
\end{proof}

It remains to check that $G(W)$ lies in the class: we show that it has girth $6$ and cyclic connectivity $6$.
We verified the following by a direct computation and, independently, in Lean.

\begin{lemma}\label{lem:cc6cut}
The blocks $P_6$ and $N_6$ are bridgeless and have girth $6$. Each
contains $3$ pairwise edge-disjoint paths between its connectors,
using distinct dangling edges at each end. The end-vertices of each
block are pairwise at distance at least $3$, and corresponding left
and right end-vertices are at distance at least $6$.

In every strip $H$ of $1$ or $2$ blocks, $|\partial_H S|\ge6$ for
every $S\subseteq V(H)$ with $|S|\ge6$. If $W$ has length $1$ or $2$, then every
cut of $G(W)$ with at least $6$ vertices on each side has at least $6$
edges.
\end{lemma}

\begin{lemma}\label{lem:cc6cyclic}
Let $W$ be a nonempty circular word over $\{P_6,N_6\}$. Then $G(W)$
is a cubic graph of girth $6$ and cyclic connectivity $6$.
\end{lemma}
\begin{proof}
The graph $G(W)$ is cubic by construction. A cycle contained in a block
has length at least $6$. A cycle using at least $2$ junction edges
has at least $3$ edges between successive junction edges. A cycle
using a single junction edge can occur only if $W$ has length $1$; it
then joins the $j$th left and the $j$th right end-vertex of the block,
which are at distance at least $6$. Every cycle thus has length at least $6$, and each copy of $A$
contains the hexagon in Figure~\ref{fig:cc6-pieces}, so the girth is $6$.

Each side of a cycle-separating cut contains a cycle, so it has at
least $6$ vertices, as Lemma~\ref{lem:cc6cut} requires. For words of length at least $3$, Lemma~\ref{lem:cc6cut} lets
us apply Lemma~\ref{lem:composition-cuts} with $m=3$, $k=6$ and $t=2$.
For words of length $1$ or $2$, use the last part of
Lemma~\ref{lem:cc6cut}. The $6$ edges leaving any copy of $A$ form a
cycle-separating cut because another copy of $A$ lies on the other side.
\end{proof}

\begin{theorem}\label{thm:cc6interval}
Let $W$ be a nonempty circular word with $a$ copies of $P_6$ and $b$
copies of $N_6$. Then $G=G(W)$ has girth $6$ and cyclic connectivity
$6$, and
\[
 |V(G)|=118a+58b,\qquad \df(G)=3a,
 \qquad m_3(G)=1-\frac{a}{59a+29b}.
\]
Consequently every rational in $[58/59,1)$ equals $m_3(G)$ for
infinitely many such graphs.
\end{theorem}

\begin{proof}
Lemmas~\ref{lem:cc6cyclic} and~\ref{lem:sumdefect} give the girth,
cyclic connectivity and defect. The block $N_6$ changes the order of $G(W)$ without changing its defect, which is how $b$ varies the ratio. The vertex counts of the blocks add,
and $|E(G)|=3|V(G)|/2$, which gives the formula for $m_3(G)$. Its
value does not change when $a$ and $b$ are multiplied by a common
positive integer, so it is attained by graphs of unbounded order.
Lemma~\ref{lem:interpolation} with $\delta=1$, $\alpha=59$ and
$\beta=29$ completes the proof.
\end{proof}

\section*{Acknowledgements}

This work was partially supported by the research grants
APVV-23-0076, VEGA 1/0173/25, and VEGA 1/0613/26.

The author used AI models from OpenAI, Anthropic, and Google to
check and improve proofs, edit text, and write portions of the code. The
author reviewed and edited the resulting material and takes full
responsibility for the article.

\end{document}